\documentclass[11pt]{amsart}
\usepackage{amsmath,amssymb,amsthm}
\usepackage[margin=2.7cm]{geometry}
\usepackage{enumitem}
\usepackage[colorlinks=true,linkcolor=blue,citecolor=blue,hypertexnames=false]{hyperref}

\usepackage{titlesec}
\titleformat{\section}
      {\normalfont\Large\bfseries}
      {\thesection}{1em}{}

\titleformat{\subsection}
      {\normalfont\large\bfseries}
      {\thesubsection}{1em}{}

\newtheorem{theorem}{Theorem}[section]
\newtheorem{lemma}[theorem]{Lemma}
\newtheorem{proposition}[theorem]{Proposition}
\newtheorem{corollary}[theorem]{Corollary}

\newtheorem{question}[theorem]{Question}

\newtheorem{maintheorem}{Theorem}

\theoremstyle{definition}
\newtheorem{definition}[theorem]{Definition}
\newtheorem{example}[theorem]{Example}
\theoremstyle{remark}
\newtheorem{remark}[theorem]{Remark}

\newcommand{\alg}[1]{\langle #1\rangle_{\mathrm{alg}}}
\newcommand{\Ann}{\operatorname{Ann}}
\newcommand{\charac}{\operatorname{char}}
\newcommand{\Ho}{H}
\newcommand{\K}{\mathbb{K}}
\newcommand{\Kb}{\overline{\mathbb{K}}}
\newcommand{\spn}{\operatorname{span}}
\newcommand{\tr}{\operatorname{tr}}

\title[Monogenic principal train algebras]{Monogenic principal train algebras \\need not be genetic}
\author{Dmitri Piontkovski}
\address{HSE University, 20 Myasnitskaya Str., Moscow 101000, Russia}
\email{dpiontkovski@hse.ru}
\author{Fouad Zitan}
\address{Laboratory of Algebra and its Applications, Faculty of Sciences, Abdelmalek Essaadi University, BP 2121, T\'etouan, Morocco}
\email{fzitan@uae.ac.ma}
\subjclass[2020]{Primary 17D92; Secondary 17A30, 17A60}
\keywords{baric algebra, genetic algebra, monogenic algebra, principal train algebra,  special train algebra, Suttles's algebra, train algebra in the sense of Lyubich}
\dedicatory{To the memory of Philip Holgate (1934--1993), a brilliant mathematician and statistician, \\Professor at Birkbeck College, University of London}

\begin{document}

\begin{abstract}
In 1984, Holgate asserted that every finite-dimensional monogenic principal train algebra is genetic. He later acknowledged inaccuracies in his argument, and no correct proof has appeared since. Working over an infinite field of characteristic different from $2$, we disprove this assertion already in dimension $5$: we construct a one-parameter family $A_5(\varepsilon)$ of pairwise non-isomorphic five-dimensional monogenic principal train algebras that are not genetic.
We also exhibit a six-dimensional monogenic principal train algebra $A_6$, again not genetic, whose weight-zero ideal is isomorphic to Suttles's classical non-nilpotent, solvable, power-associative nilalgebra. Moreover, $A_5(0)$ embeds in $A_6$ as a monogenic subalgebra whenever the characteristic is also different from $5$. All these counterexamples are train algebras even in the sense of Lyubich. Complementing these examples, we establish three dimension bounds:  every principal train algebra of dimension at most $3$ is special train, every one of dimension at most $4$ is genetic, and every one of dimension at most $5$  has a nilpotent weight-zero ideal. Each bound is sharp, even among monogenic algebras. Finally, we locate the gap  in Holgate's argument: an unjustified passage
to the quotient involving descending chains of ideals.
\end{abstract}

\maketitle

\section{Introduction}

Genetic algebras and the related classes studied here were introduced to model heredity in populations. An element $x$ of weight one ($\omega(x)=1$) represents a population state, the product $xy$ the offspring distribution of a cross between $x$ and $y$, and $x^2$ random mating within $x$. Two kinds of powers are then natural, both of biological and mathematical interest. The principal powers $x,x^2,x^3=x^2x,\dots$ describe repeated backcrossing with the founder $x$, whereas the plenary powers $x,x^2,(x^2)^2,\dots$ describe successive generations of random mating; in general they differ (see~\cite{PZ2}). A monogenic algebra, the object of this paper, is spanned by all populations obtainable from one founder $x$ by arbitrary sequences of crosses, that is, by all nonassociative monomials in $x$.

Genetic algebras and train algebras were introduced by Etherington in connection with population genetics \cite{Eth39, Eth41} as an algebraic language for Mendelian inheritance. Schafer \cite{Sch49} defined genetic algebras through the characteristic polynomials of multiplication operators, and Gonshor \cite{Gon60,Gon71} through canonical bases. The two definitions are equivalent (Remark~\ref{rem:GS}), and we take Gonshor's as the primary one. Every genetic algebra is a principal train algebra, and the converse fails. We refer to \cite{WB80} and \cite{Lyu92} for background.

Throughout, $\K$ is an infinite field of characteristic different
from~$2$, and all algebras are finite-dimensional and commutative (but not necessarily associative) over~$\K$, unless stated otherwise.

\subsection{Holgate's assertion}
The main object of this paper is the following statement. In 1984, Holgate asserted --- \cite[p.~317, Corollary to Theorem 1]{Hol84} --- that principal train algebras generated by a single element are special triangular. What Holgate calls \emph{special triangular} is what we call \emph{genetic}: the multiplication operators are simultaneously triangular in a canonical basis. It should not be confused with the special train algebras of Etherington (see \cite{Gon60,WB80}), a different and strictly stronger notion: every special train algebra is genetic, but the algebras $A_4(\mu)$ of Proposition~\ref{prop:A4} are genetic and not special train. We examine Holgate's assertion in the finite-dimensional setting relevant to principal train algebras. Holgate subsequently  returned to it in a conference lecture \cite[p.~31]{Hol89}, acknowledging inaccuracies in the intermediate steps of the original proof and proposing a correction which, in our view, does not make the argument rigorous. The statement reads:

\medskip
\noindent\textbf{Assertion (Holgate).} \emph{Every finite-dimensional monogenic principal train algebra is genetic.}
\medskip

The corollary in \cite{Hol84}, which concerns algebras of arbitrary dimension, is derived there from a lemma about homomorphic images of infinite-dimensional algebras. The proof of that lemma does not justify the passage of a zero intersection of descending ideals to the quotient. Section~\ref{sec:quotient} explains this error and shows that the equality used in the proof of that lemma fails for the projection of the free algebra onto the five-dimensional examples constructed below. To our knowledge, no proof of Holgate's assertion has appeared since,  and its validity  remained open for four decades, until the present work. On the other hand, in \cite{Hol88}, Holgate constructed a five-dimensional principal train algebra generated by two elements which is not genetic, and concluded that his result on monogenic algebras was best possible \cite[remark (ii)]{Hol88}. In the same remark, he refers to \cite{Hol89} for corrections to \cite{Hol84}; as noted above, these do not settle the matter.

We show that the assertion is false, already in dimension $5$ (Theorems~\ref{thm:A6} and~\ref{thm:A5}). More precisely, there is a one-parameter family $A_5(\varepsilon)$, $\varepsilon\in \K{}$, of monogenic principal train algebras of dimension $5$ that are not genetic, together with a six-dimensional monogenic example $A_6$ that is likewise not genetic. Moreover, the weight-zero ideal of $A_6$ is isomorphic to Suttles's classical non-nilpotent, solvable, power-associative
nilalgebra.
We emphasize that these counterexamples are train algebras even in the sense of Lyubich: the characteristic polynomial of the multiplication operator $L_x$ depends only on $\omega(x)$. Consequently, Holgate's assertion fails even for this stronger notion. In addition, the algebras $A_5(\varepsilon)$ are pairwise non-isomorphic, because the principal train polynomial $X^4(X-1)(X-\varepsilon)$ determines $\varepsilon$. Among them, $A_5=A_5(0)$ is a monogenic subalgebra of $A_6$ (Proposition~\ref{prop:inside}; this requires $\charac \K\neq 5$). This parallels the way in which Holgate's five-dimensional example \cite{Hol88} was obtained from Abraham's six-dimensional one \cite{Abr76}, but with one generator instead of two. It is the only member of the family that can embed in $A_6$ (Remark~\ref{rem:parallel}(c)).

Our counterexamples to Holgate's assertion, namely $A_5(\varepsilon)$ and $A_6$, have ranks 6 and 7, respectively. For ranks 2 and 3, the stronger special train property follows from the classical results of Etherington \cite{Eth40}, Abraham \cite[Th.~2]{Abr76} (in characteristic zero) and  W\"orz-Busekros \cite[Th.~3.32]{WB80} (in characteristic different from 2), without any monogenicity assumption. For rank 4, however,  L\'opez-S\'anchez and Rodr\'iguez Santa Mar\'ia \cite[Th.~2]{LSRS96} established that every monogenic principal train algebra of this rank over an infinite field of characteristic different from 2 and 3 is special train, and hence genetic. This leaves an intriguing open question at the intermediate rank 5: must every finite-dimensional monogenic principal train algebra of this rank be genetic, in characteristic different from $2$ and $3$? We return to this question in Section~\ref{sec:examples}.

Holgate also applied his corollary \cite{Hol84} to deduce that every finite-dimensional principal train algebra satisfies a plenary train identity \cite[Th.~3]{Hol84}. This second assertion is also false, as we show in our companion paper \cite{PZ2}, using the family  $A_5(\varepsilon)$ constructed in the present paper. The companion paper also includes an investigation of plenary train algebras and their idempotents.

\subsection{Optimality, and two statements attributed to Abraham}
Having found five-dimensional counterexamples, it is natural to ask whether dimension $5$ is optimal for Holgate's assertion. The question leads to two statements concerning dimension $4$, both attributed to Abraham \cite{Abr76}. Holgate \cite[remark (i)]{Hol88} writes that Abraham showed every principal train algebra of dimension at most $4$ to be genetic. Ouattara \cite[\S3]{Oua91} writes that, in general, every principal train algebra of dimension at most $4$ is special train, again with a reference to \cite{Abr76}. We have not found either statement in \cite{Abr76} (pp.~53--58). Its results concern the rank rather than the dimension. In fact, Abraham proves that, in characteristic zero, principal train algebras of rank $3$ are special train (rank $2$ being due to Etherington, see \cite[Th.~2]{Abr76}), and that those of higher rank need not be genetic. W\"orz-Busekros \cite[Th.~3.32, p.~60]{WB80} extended the rank $3$ result to characteristic different from $2$.

The two invariants $\operatorname{rank}A$ (the degree of the principal train polynomial, Definition~\ref{def:principal-train}) and $\dim A$ are related by the well-known inequality $\operatorname{rank}A\le\dim A+1$ \cite[Prop.~3.5.12 and Cor.~3.5.13]{Lyu92}; see also Lemma~\ref{lem:charpoly}.\footnote{Lyubich's train rank is in fact the largest $\rho$ such that $\{x,x^2,\dots,x^\rho\}$ is a linearly independent set for some $x$. It is one less than the rank used here, and obviously $\rho\le\dim A$.} Thus, a statement about algebras of rank $3$ says nothing about all algebras of dimension at most $4$, whose rank may be as large as $5$.

In view of our five-dimensional counterexamples, the first statement, that every principal train algebra of dimension at most $4$ is genetic, is best possible. We prove it (Theorem~A), without any hypothesis on the number of generators. In a different direction, Ouattara proved that every power-associative principal train algebra of dimension at most $5$ is genetic \cite[Th.~4.1]{OuaJ91}. Theorem~A does not assume power-associativity but is limited to dimension at most $4$. In dimension $5$, the power-associativity assumption cannot be dropped: the algebras $A_5(\varepsilon)$ are not genetic and not power-associative (Remark~\ref{rem:discussion}(b)). The second statement, that every principal train algebra of dimension at most $4$ is special train, is false: the monogenic algebras $A_4(\mu)$ of Proposition~\ref{prop:A4} are genetic but not special train. The correct bound for the special train property is dimension $3$ (Theorem~B), which extends the classical result for ranks 2 and 3 to all principal train algebras of dimension at most $3$, whose rank may reach $4$. Ouattara's result in \cite[Th.~3.1]{Oua91} is nevertheless correct, because it concerns Bernstein algebras that are also principal train algebras (Remark~\ref{rem:Ouattara}).

Holgate's assertion and the two statements attributed to Abraham naturally raise the same question: how small can a principal train algebra be if it fails to be genetic or special train, with or without the requirement of a single generator? The answers are collected in Corollary~\ref{cor:least}; all bounds are achieved by monogenic algebras. Corollary~\ref{cor:least} also contains a third bound, of a different nature: by Theorem~C, the weight-zero ideal of a principal train algebra of dimension at most $5$ is always nilpotent. Thus, the six-dimensional algebra $A_6$, whose weight-zero ideal is Suttles's classical non-nilpotent nilalgebra, has the least possible dimension with this property. The proof of Theorem~C is based on the classification results of Elduque and Labra \cite{EL07, EL08} and of Gerstenhaber and Myung \cite{GM75} in low dimension.

\subsection{Main results}
Recall that $\K{}$ is an infinite field of characteristic different from $2$. Each of the following three theorems states that every principal train algebra of sufficiently small dimension has a given property, and that the dimension bound is sharp.

\begin{maintheorem}
Every commutative principal train algebra of dimension at most $4$ over $\K{}$ is genetic. The dimension $4$ is best possible, even if the algebra is monogenic.
\end{maintheorem}
\begin{maintheorem}
Every commutative principal train algebra of dimension at most $3$ over $\K{}$ is special train. The dimension $3$ is best possible, even if the algebra is monogenic.
\end{maintheorem}
\begin{maintheorem}
Every commutative principal train algebra of dimension at most $5$ over $\K{}$ has a nilpotent weight-zero ideal. The dimension $5$ is best possible, even if the algebra is monogenic.
\end{maintheorem}

Theorems A, B and C are proved in Section~\ref{sec:thmA}; the three sharpness statements are Corollary~\ref{cor:least}(a)--(c). Recall that special train algebras are genetic (Remark~\ref{rem:hierarchy}) and that the weight-zero ideal of a genetic algebra is nilpotent, as follows from \eqref{eq:flag} in Section~\ref{sec:prelim}. Therefore, Theorems B, A and C (in this order) concern three successively weaker properties of a principal train algebra: the special train property, the genetic property, and the nilpotency of the weight-zero ideal. The corresponding dimension bounds $3$, $4$ and $5$ are all sharp. The counterexamples exploit the fact that the train identity controls only the principal powers of an element, whereas geneticity controls all composites of multiplication operators.

\subsection{Organization}
Section~\ref{sec:prelim} fixes definitions and recalls the notions of geneticity (Gonshor, Schafer), of principal train algebra and of train algebra in the sense of Lyubich. Section~\ref{sec:tools} develops the technical tools used throughout the remainder of the paper. Section~\ref{sec:thmA} proves Theorems A, B and C. Section~\ref{sec:examples} presents the examples $A_4(\mu)$, $A_5(\varepsilon)$, $A_6$, proves that their dimensions are minimal (Corollary~\ref{cor:least}), and compares them with the classical examples of Abraham, Holgate and Ouattara. Finally, Section~\ref{sec:quotient} is devoted to the gap in Holgate's original argument. 


\section{Preliminaries}\label{sec:prelim}

Unless otherwise stated, all algebras are commutative and finite-dimensional over $\K$, but not necessarily associative. An algebra $A$ is said to be \emph{baric} if there exists a nonzero algebra homomorphism $\omega\colon A\to\K$, called the \emph{weight homomorphism} of $A$. We write $N=\ker\omega$, an ideal of codimension one, called the \emph{weight-zero ideal} of $A$, and $\Ho=\{x\in A:\omega(x)=1\}$, the \emph{unit affine hyperplane}. For every $a\in A$ with $\omega(a)\neq 0$, we have the direct sum $A=\K a\oplus N$. The \emph{principal powers} of an element $x\in A$ are defined by $x^1=x$ and $x^{k+1}=x^k x$. We say that $A$ is \emph{special train} if $N$ is nilpotent, that is, $N^{\langle k\rangle}=0$ for some $k$,  and if every $N^{\langle k\rangle}$ is an ideal of $A$. Here  $N^{\langle1\rangle}=N$ and $N^{\langle k+1\rangle}=N^{\langle k\rangle}N$ are the right powers of $N$. For commutative algebras, nilpotency in the usual sense
(all products of $s$ elements vanish for some $s$, regardless of parenthesization) and right nilpotency
($N^{\langle k\rangle}=0$ for some $k$) are equivalent,
although the corresponding indices may differ
\cite[Proposition~1, p.~82]{ZSSS82}.
The algebra $A$ is \emph{power-associative} if the subalgebra generated by any single element of $A$ is associative; it is a \emph{Bernstein algebra} if $(x^2)^2=\omega(x)^2x^2$ for all $x\in A$. We denote by $L_a$ the multiplication operator $x\mapsto ax$. Products of operators denote composition, so that $L_aL_b(x)=a(bx)$.
A commutative algebra $N$ is a \emph{right-nilalgebra} if every element
$u\in N$ satisfies $u^k=0$ for some $k$. The least integer $k$ such that $u^k=0$ for all $u\in N$ is called the \emph{right-nilindex} of $N$ \cite{EL07}.

\begin{definition}\label{def:principal-train}
A baric algebra $(A,\omega)$ is a \emph{principal train algebra} if there are $m\ge2$ and $a_1,\dots,a_{m-1}\in\K$ with
\begin{equation}\tag{T}
x^m+a_1\omega(x)x^{m-1}+\dots+a_{m-1}\omega(x)^{m-1}x=0\qquad(x\in A).
\end{equation}
The least such $m$ is the \emph{rank} of $A$. Put $a_0=1$ and $P(X)=\sum_{j=0}^{m-1} a_jX^{m-j}$. Applying $\omega$ to (T) gives  $P(1)=0$; moreover $X$ divides $P$, since $P$ has no constant term. Hence $P(X)=X(X-1)Q(X)$ with $Q(X)=\prod_{i=1}^{m-2}(X-\lambda_i)$. The $\lambda_i$, lying in an algebraic closure $\Kb$ of $\K$ and counted with multiplicities, are the \emph{principal train roots}, while the polynomial $P(X)\in \K[X]$ is the \emph{principal train polynomial} of $A$.
\end{definition}

Explicitly, $Q(X)=\sum_{j=0}^{m-2}a_j(1+X+\dots+X^{m-j-2})$. Because $\K$ is infinite, (T) remains valid in $A\otimes L$ for every extension $L$ of $\K$ (Remark~\ref{rem:reduction}(a)), in particular for $\Kb$. Consequently, from \S~\ref{sec:N} through \S~\ref{sec:thmA}, we may and shall assume that $\K$ is algebraically closed (Remark~\ref{rem:reduction}). If $x\in N=\ker \omega$, then (T) reduces to $x^m=0$, where $m$ is the rank, so every element of $N$ is right-nilpotent of index at most~$m$.

\begin{definition}
A \emph{canonical basis} of a baric algebra $(A, \omega)$ is a basis $c_0,c_1,\dots,c_n$ with $\omega(c_0)=1$ and $c_1,\dots,c_n$ a basis of $N$, such that
\begin{enumerate}[label=(G\arabic*)]
\item $c_0^2-c_0\in N$,
\item $c_0c_j\in \text{span}\{c_j, \dots, c_n\}\;\;\;\;\; \;\;\qquad \qquad \qquad \quad (1\leq j\leq n)$,
\item $c_ic_j\in \text{span}\{c_l : l> \max(i, j)\}\;\;\;\;\; \;\;\qquad \qquad (1\leq i, j\leq n)$.
\end{enumerate}
An empty span means zero. Condition (G1) is automatic, because $\omega(c^2_0-c_0)=\omega(c_0)^2-\omega(c_0)=0$, but we keep it to make the multiplication rules explicit, as in \cite[\S3.5, p.~107]{Lyu92}.

$A$ is called \emph{genetic in Gonshor's sense} if the extension algebra $A\otimes L$ has a canonical basis with $c_0\in A$ for some algebraic extension $L$ of $\K$. Unless stated otherwise, \emph{genetic} means genetic in Gonshor's sense. Writing $c_ic_j=\sum_k\lambda_{ijk}\,c_k$, we obtain from (G2) that $c_0c_j=\sum_{k\geq j}\lambda_{0jk}\,c_k$ $(1\leq j\leq n)$, and the scalars $\lambda_{0jj}$ are the \emph{train roots} of $A$ \cite[p.~41]{Gon60}. In other words, they are the diagonal entries of the triangular matrix of the restriction of $L_{c_0}$ to $N$ in the basis $c_1, \dots, c_n$. A canonical basis is not unique, but the train roots do not depend on its choice (up to order). Together with $1$, they are the eigenvalues of $L_x$ on $A$, counted with multiplicities, for any $x$ with $\omega(x)=1$ \cite[p.~45]{WB80}. Being a principal train
algebra, a genetic algebra $A$ also has principal train roots
(Definition~\ref{def:principal-train}), which should not be confused with its train
roots: every principal train root is a train root, but $\tfrac12$ may be a train
root without being a principal one; see the remark below. 
\end{definition}

\begin{remark}\label{rem:roots}
Every principal train root of a genetic algebra is a train
root (counted with multiplicities), and every train root
different from $\tfrac12$ is a principal train root; see \cite[p.~41]{Gon60} and
\cite[p.~314]{Hol84}. In particular,
$\tfrac12$ may be a train root without being a principal train
root. For example, let $A=\K e\oplus\K u\oplus\K v$ with
$\omega(e)=1$, $\omega(u)=\omega(v)=0$, $e^2=e$,
$eu=\tfrac12u$, $ev=0$, all other products of basis vectors
being zero. Then $c_0=e$, $c_1=u$, $c_2=v$ is a canonical
basis, so the train roots of the genetic algebra $A$ are $\tfrac12$ and $0$. For
$x=\omega(x)e+\alpha u+\beta v\in A$ one finds
$x^3=\omega(x)\,x^2$, whereas $x^2\ne\omega(x)\,x$ in general.
Thus $A$ has rank $3$, with principal train polynomial $P(X)=X^2(X-1)$, and its only principal
train root is $0$, although $\tfrac12$ is a train root.
\end{remark}

Given a canonical basis, put $F_j=\operatorname{span}\{c_j,\dots,c_n\}$ for $1\le j\le n+1$ (so $F_1=N$, $F_{n+1}=0$). We call $F_1\supset F_2\supset\dots\supset F_{n+1}=0$ the \emph{flag} of the canonical basis. Conditions (G2) and (G3) say exactly that
\begin{equation}\label{eq:flag}
c_0F_j\subseteq F_j,\qquad NF_j\subseteq F_{j+1}.
\end{equation}
Consequently, writing $a= \omega(a)c_0+v$ with $v\in N$, we get $aF_j\subseteq F_j$ for every $a\in A$, and $aF_j\subseteq F_{j+1}$ for every $a\in N$.

Only $c_0$ is required to lie in $A$: the other $c_i$ lie in $N\otimes L$ and need not belong to $N$, because they are built from eigenvectors of operators whose eigenvalues may lie outside $\K$. The requirement on $c_0$ is harmless: if $c_0,c_1,\dots,c_n$ is a canonical basis, then so is $c_0+v,c_1,\dots,c_n$ for $v\in N\otimes L$, because $vF_j\subseteq F_{j+1}$ by \eqref{eq:flag}. Hence $c_0$ may be replaced by any element $a$ of $A$ of weight one (take $v=a-c_0$).

Write $\chi_T(\lambda)=\det(\lambda I-T)$ for the characteristic polynomial of an endomorphism $T$ of a finite-dimensional vector space.

\begin{definition}[Schafer \cite{Sch49}]\label{def:schafer}
A finite-dimensional baric algebra $(A,\omega)$ is \emph{genetic in Schafer's sense} if, for each polynomial $f$ in noncommuting variables $X_1,\dots,X_j$, the coefficients of the characteristic polynomial
$$\chi_{f(L_{a_1},\dots,L_{a_j})}(\lambda)$$
depend on $a_1,\dots,a_j\in A$ only through $\omega(a_1),\dots,\omega(a_j)$. Constant terms are interpreted as scalar multiples of the identity operator $I$.
\end{definition}

\begin{remark}[Gonshor and Schafer]
\label{rem:GS}
Genetic algebras in Gonshor's sense and in Schafer's sense coincide: this is \cite[Th.~2.1]{Gon71} (over $\mathbb C$) and, for an arbitrary field with the definition used here, \cite[Th.~3.13]{WB80}. The proofs of the main results do not use this equivalence: Lemma~\ref{lem:obstruction} treats both formulations separately. It is recalled only to state the hierarchy below.
\end{remark}

\begin{definition}[Lyubich \cite{Lyu92}]\label{def:lyubich}
A baric algebra $(A,\omega)$ is a \emph{train algebra in the sense of Lyubich} if, for every $z\in A$, the characteristic polynomial of the multiplication operator $L_z$ on $A$ itself depends only on $\omega(z)$ \cite[p.~110, (3.5.5)]{Lyu92}.
\end{definition}

Taking $f=X_1$ in Definition~\ref{def:schafer} shows that every algebra which is genetic in Schafer's sense, and hence every genetic algebra (Remark~\ref{rem:GS}), is a train algebra in the sense of Lyubich. Moreover, every train algebra in the sense of Lyubich is a principal train algebra \cite{Lyu92}: the characteristic polynomial of $L_z$, of degree $\ell=\dim A$, has the form $\sum_{k=0}^{\ell}\sigma_k(\omega(z))\,\lambda^{\ell-k}$ with $\sigma_0=1$. Since $L_{\tau z}=\tau L_z$ for $\tau\in\K{}$, one has $\sigma_k(\tau s)=\tau^k\sigma_k(s)$ for all $\tau, s\in\K{}$. Taking $s=1$ shows that
$\sigma_k(\tau)=a_k\tau^k$ with $a_k=\sigma_k(1)$. In view of the Cayley--Hamilton theorem, this polynomial annihilates $L_z$; applying it to $z$ and using $L_z^k(z)=z^{k+1}$ gives an identity of the form (T) with $m=\ell+1$ (the rank of $A$ may be smaller). We shall see that the algebras of Section~\ref{sec:examples} are train algebras in the sense of Lyubich (Proposition~\ref{prop:exLyubich}).

\begin{remark}[the hierarchy of the classes]\label{rem:hierarchy}
For finite-dimensional commutative baric algebras one has
\smallskip
\begin{center}
\setlength{\fboxsep}{9pt}\setlength{\fboxrule}{0.8pt}
\fbox{\parbox{0.94\textwidth}{\centering\small
special train\ $\Longrightarrow$\ genetic\ $\Longrightarrow$\ train in the sense of Lyubich\ $\Longrightarrow$\ principal train}}
\end{center}

\medskip
\noindent where ``genetic'' is equivalent to ``genetic in Schafer's sense''.
The first implication is due to Gonshor \cite{Gon60}; the second and the third were established above (Remark~\ref{rem:GS} and the discussion following Definition~\ref{def:lyubich}). The first two implications are not reversible: the algebras $A_4(\mu)$ are genetic but not special train, whereas  Abraham's algebras \cite{Abr76}, $A_5(\varepsilon)$ and $A_6$ are train algebras in the sense of Lyubich which are not genetic. In dimension at most~$4$ the last three classes coincide (Corollary~\ref{cor:lyubich4}); we do not discuss here whether the last implication is reversible in general. On the other hand, the \emph{plenary train condition} (studied in the companion paper \cite{PZ2}), involving the \emph{plenary powers} $x^{[1]}=x$ and $x^{[k+1]}=x^{[k]}x^{[k]}$, does not fit into this chain. It is implied by geneticity \cite{Eth41, GF00, WB80}, but not by the Lyubich property (see the algebras $A_5(\varepsilon)$ with $2\varepsilon\notin\{0,1\}$ in~\cite{PZ2}). It does not imply the principal train property, because Bernstein algebras satisfy $x^{[3]}=x^{[2]}$ on $\Ho$ without being principal train algebras in general (see \cite{Lyu92, Oua91}).
\end{remark}

\section{Technical tools}\label{sec:tools}
This section collects the tools used in the rest of the paper: an obstruction to geneticity and a construction of baric extensions, both used for the examples; a criterion for computing the rank; and, when $\dim N\leq 3$, a key lemma producing a one-dimensional ideal inside $N$, which is the main step in the proof of Theorem~A. Combined with an induction on the dimension, this lemma proves Theorem~A (Section~\ref{sec:thmA}).

\subsection{An obstruction to geneticity}

We exclude both formulations of geneticity directly, without using their equivalence (Remark~\ref{rem:GS}), so as to keep the arguments of Section~\ref{sec:examples} free of any field-dependent subtlety.

\begin{lemma}[obstruction to geneticity]\label{lem:obstruction}
Let $(A,\omega)$ be a finite-dimensional baric algebra and let $a_1,\dots,a_j\in A$ be such that $a_t\in N$ for some $t\in\{1,\dots,j\}$. Put $T=L_{a_1}\cdots L_{a_j}$.
\begin{enumerate}[label=(\roman*)]
\item If $A$ is genetic in Schafer's sense, then $T$ is nilpotent.
\item If $A$ has a canonical basis, then $TF_i\subseteq F_{i+1}$ for every $i$; in particular, $T$ is nilpotent on $N$, and on $A$.
\end{enumerate}
Consequently, if $T$ has a nonzero eigenvalue, then $A$ is neither genetic in Schafer's sense nor genetic in the sense of canonical bases, over $\K$ or over any algebraic extension of $\K$.
\end{lemma}

\begin{proof}
(i) The tuples $(a_1,\dots,a_t,\dots,a_j)$ and $(a_1,\dots,0,\dots,a_j)$ (with $a_t$ replaced by $0$) have the same weights, since $\omega(a_t)=0=\omega(0)$. By Definition~\ref{def:schafer}, applied to $f(X_1,\dots,X_j)=X_1\cdots X_j$,
\[
\chi_{L_{a_1}\cdots L_{a_t}\cdots L_{a_j}}(\lambda)=\chi_{L_{a_1}\cdots L_0\cdots L_{a_j}}(\lambda)=\chi_0(\lambda)=\lambda^{\dim A},
\]
since inserting the zero operator into a composition of linear maps yields the zero operator. Nilpotency follows from the Cayley--Hamilton theorem.

(ii) By \eqref{eq:flag}, each $L_{a_i}$ maps every $F_l$ into itself, and $L_{a_t}$ maps $F_l$ into $F_{l+1}$ because $a_t\in N$.
It follows that $TF_l\subseteq F_{l+1}$ for every $l$, so $T^kF_1\subseteq F_{1+k}$, which is zero for $k=n=\dim N$ (recall $F_1=N$ and $F_{n+1}=0$); thus $T$ is nilpotent on $N=F_1$. We now deduce the nilpotency of $T$ on $A$ from that on $N$: $T$ induces the zero map on $A/N$ ($a_t$ acts there as multiplication by $\omega(a_t)=0$), so $TA\subseteq N$ and $T^{n+1}A\subseteq T^nN=0$.

For the last assertion, let $L$ be an algebraic extension of $\K$, and
consider the baric algebra $(A\otimes L,\omega_L)$, where
$\omega_L=\omega\otimes\mathrm{id}_L$. Since $\omega_L(a_t\otimes1)=\omega(a_t)=0$,
parts (i) and (ii) apply to $a_1\otimes1,\dots,a_j\otimes1$ in $A\otimes L$.
The corresponding operator is $T\otimes\mathrm{id}_L$, which has the same characteristic polynomial as $T$; hence it is not nilpotent, because $T$ has a nonzero eigenvalue. If $A\otimes L$ were genetic in Schafer's sense, (i) would force $T\otimes\mathrm{id}_L$ to be nilpotent; if $A\otimes L$ had a canonical basis, (ii) would force the same. Both are impossible.
\end{proof}

The hypothesis of the Lemma requires only that at least \emph{one} of the factors
$a_1,\dots,a_j$ have weight zero, whatever the weights of the others. Part (i) uses only Definition~\ref{def:schafer}, whereas part (ii) uses only the inclusions \eqref{eq:flag} satisfied by the flag of a canonical basis. 
For instance, in the algebra $A_5(\varepsilon)$ below, the obstruction is the
operator $L_nL_e$, which has one factor of weight zero and one of weight one.

\subsection{Reduction to an algebraically closed field}\label{ssec:reduction}

\begin{remark}[reduction to $\Kb$]\label{rem:reduction}
Let $A$ be a principal train algebra over $\K$.
\begin{enumerate}[label=(\alph*)]
\item The principal train identity  (T) holds in $A\otimes L$ for every extension $L$ of $\K$. Indeed, the left-hand side of (T) is a polynomial map with coefficients in $\K$ which vanishes at every point of $A$. Since $\K$ is infinite, it is the zero polynomial map, so it also vanishes on $A\otimes L$. Moreover, the rank does not depend on $L$: the existence of $a_1,\dots,a_{m-1}$ satisfying (T) is the solvability of a linear system in the unknowns $a_1,\dots,a_{m-1}$,
with coefficients in $\K$ (obtained by expanding (T) in a $\K$-basis of
$A$); a linear system with coefficients in $\K$ is solvable over $\K$ if and
only if it is solvable over $L$.
\item Since $\Kb$ is an algebraic extension of $\K$, a canonical basis of $A\otimes\Kb$ with $c_0=e\in A$ gives, by definition, that $A$ is genetic.
\item For every $k$, $N^{\langle k\rangle}\otimes\Kb=(N\otimes\Kb)^{\langle k\rangle}$, and a subspace $U\subseteq A$ is an ideal of $A$ if and only if $U\otimes\Kb$ is an ideal of $A\otimes\Kb$ (test the inclusion $UA\subseteq U$ on a $\K$-basis of $A$; for the converse implication note that $U=(U\otimes \Kb)\cap A$). Hence nilpotency of $N$ and the special train property may be checked over $\Kb$.
\end{enumerate}
\end{remark}

\subsection{Baric extensions}\label{ssec:extensions}

The following general construction underlies the six-dimensional example of Section~\ref{sec:examples} and the classical examples with which it is compared (\S\ref{ssec:comparison}).

\begin{proposition}\label{prop:ext1}
Let $\mathcal N$ be a commutative algebra, $D\in\operatorname{End}_\K(\mathcal N)$, $u\in \mathcal N$, and let $A=\K e\oplus \mathcal N$ with
\begin{equation}\label{eq:ext}
e^2=e+u,\qquad ex=D(x)\quad(x\in \mathcal N),
\end{equation}
the product of $\mathcal N$ being retained. Define $\omega(\alpha e+x)=\alpha$. Then the following statements hold.
\begin{enumerate}[label=(\roman*)]
\item $(A,\omega)$ is baric and $\mathcal N=\ker\omega$ is an ideal of $A$;
\item  $\alg{e}=\K e\oplus \mathcal N[D,u]$, where $\mathcal N[D, u]$ denotes the smallest $D$-invariant subalgebra of $\mathcal N$ containing $u$.
\end{enumerate}
\end{proposition}

\begin{proof}
(i) For $\alpha,\beta\in\K$ and $x,y\in \mathcal N$, using $e^2=e+u$ and $ex=D(x)$,
\[
(\alpha e+x)(\beta e+y)=\alpha\beta\,e^2+\alpha\,ey+\beta\,xe+xy=\alpha\beta\,e+\bigl(\alpha\beta\,u+\alpha D(y)+\beta D(x)+xy\bigr),
\]
and the term in brackets lies in $\mathcal N$. The coefficient of $e$ is $\alpha\beta=\omega(\alpha e+x)\,\omega(\beta e+y)$, so $\omega$ is multiplicative; it is nonzero since $\omega(e)=1$. The same formula shows that a product of an element of $A$ with an element of $\mathcal N$ lies in $\mathcal N$, so $\mathcal N=\ker\omega$ is an ideal.

(ii) Put $S=\mathcal N[D,u]$. We prove the two inclusions.

\emph{($\subseteq$)} The space $\K e\oplus S$ is a subalgebra of $A$.  By the formula in (i), the product of $\alpha e+x$ and $\beta e+y$ with $x,y\in S$ has $\mathcal N$-part $\alpha\beta u+\alpha D(y)+\beta D(x)+xy$. This lies in $S$, because $u\in S$, $D(S)\subseteq S$, and $S$ is closed under multiplication. It contains $e$, hence contains $\alg{e}$.

\emph{($\supseteq$)} Put $R=\alg{e}\cap \mathcal N$. It is a subalgebra of $\mathcal N$, and it contains $u=e^2-e$. It is $D$-invariant: if $z\in R$, then $D(z)=ez$ is a product of two elements of $\alg{e}$ and belongs to $\mathcal N$, so $D(z)\in R$. By minimality of $S$, $S\subseteq R$. Finally every $a=\alpha e+x\in\alg{e}$ has $x=a-\alpha e\in\alg{e}\cap \mathcal N=R$, so $\alg{e}=\K e\oplus R\supseteq\K e\oplus S$.
\end{proof}

\subsection{The train relation}\label{ssec:trainrel}
For the rest of this section, and throughout Section~\ref{sec:thmA}, $A$ denotes a principal train algebra with train polynomial $P(X)=X(X-1)Q(X)$. We fix $e\in\Ho$ and write $A=\K e\oplus N$, where $N=\ker\omega$ and $n=\dim N$. The weight-zero ideal $N$ plays the central role in what follows: \S\ref{sec:N} determines its possible shapes when $\dim N\leq 3$, and \S\ref{sec:key} extracts from it a one-dimensional ideal, the key step in the proof of Theorem~A. Put
\[
E=L_e|_N,\qquad \Lambda_u=L_u|_N\ (u\in N),\qquad M_x=L_x|_N=E+\Lambda_u\ \ (x=e+u\in\Ho).
\]
Here $N$ is invariant under every $L_a$ ($a\in A$), because $N$ is an
ideal, so these restrictions to $N$ are well defined; the last equality
holds because the map $a\mapsto L_a$ is linear and $x=e+u$.

\begin{lemma}[train relation]\label{lem:train}
For $x\in\Ho$ put $d(x)=x^2-x\in N$. Then $x^{k+1}-x^k=M_x^{k-1}\,d(x)$ for $k\ge1$, and $Q(M_x)\,d(x)=0$.
\end{lemma}

\begin{proof}
Note first that $d(x)\in N$, because $\omega(x^2-x)=1-1=0$.

\emph{First formula.} For $k=1$ it reads $x^2-x=d(x)$. Let $k\ge2$ and assume $x^k-x^{k-1}=M_x^{k-2}\,d(x)$, a vector of $N$ ($N$ is an ideal). Since $x^{j+1}=xx^j=L_x\,x^j$ for every $j$, we get $x^{k+1}-x^k=L_x(x^k-x^{k-1})$. On $N$ the operator $L_x$ is $M_x$, so $x^{k+1}-x^k=M_x^{k-1}\,d(x)$.

\emph{Second formula.} Adding the first formula for $k=1,\dots,r-1$ gives $x^r=x+\sum_{i=1}^{r-1}M_x^{i-1}\,d(x)$. Write (T) for $\omega(x)=1$ as $\sum_{j=0}^{m-1}a_j\,x^{m-j}=0$ ($a_0=1$) and substitute:
\[
0=\Biggl(\sum_{j=0}^{m-1}a_j\Biggr)x+\sum_{j=0}^{m-2}a_j\left(1+M_x+\dots+M_x^{m-j-2}\right)d(x).
\]
The first sum is $P(1)=0$, and the second term is $Q(M_x)d(x)$ by the explicit formula for $Q$ recalled in \S2 (the index $j=m-1$ contributes nothing, because  $x^1=x$ has no $d$-part).
\end{proof}

\begin{lemma}\label{lem:nil}
 For each $u\in N$, one has $u^{n+1}=0$.
\end{lemma}

\begin{proof}
Since $\omega(u)=0$, (T) reads $u^m=0$. Let $Z=\operatorname{span}\{u,u^2,u^3,\dots\}$. As $u^{k+1}=L_uu^k$, we have $Z=\K[L_u]u$, so $Z$ is $L_u$-invariant, and $Z\subseteq N$ because $N$ is an ideal.

Moreover $L_u^{m-1}u=u^m=0$, and since the powers of $L_u$ commute, $L_u^{m-1}$
annihilates every vector $L_u^iu$, that is, all of $Z$. Thus $L_u$ is nilpotent on
$Z$, and a nilpotent operator on a space of dimension $r=\dim Z\le n$ has
$r$-th power zero: $L_u^ru=u^{r+1}=0$. Then $u^{n+1}=L_u^{\,n-r}\,u^{r+1}=0$.
\end{proof}

\subsection{Train identities and rank}\label{ssec:rank}

\begin{lemma}[from characteristic polynomials to train identities]\label{lem:charpoly}
Let $(A,\omega)$ be a finite-dimensional baric algebra, $n=\dim N$, and let $\mu_1,\dots,\mu_n\in\K$ be such that
\[
\det\bigl(\lambda-L_x|_N\bigr)=\prod_{i=1}^n\bigl(\lambda-\mu_i\,\omega(x)\bigr)\qquad(x\in A).
\]
Then $A$ is a train algebra in the sense of Lyubich, and it
satisfies an identity of the form {\rm(T)} of degree $n+2=\dim
A+1$, with polynomial $X(X-1)\prod_{i=1}^n(X-\mu_i)$. This identity
need not be of least degree. In particular,
$\operatorname{rank}A\le\dim A+1$.
\end{lemma}

\begin{proof}
Since $N$ is an ideal and $L_x$ induces on $A/N$ the multiplication by $\omega(x)$, we have
\[
\chi_{L_x}(\lambda)=\bigl(\lambda-\omega(x)\bigr)\prod_{i=1}^n\bigl(\lambda-\mu_i\omega(x)\bigr)=\sum_{k=0}^{n+1}b_k\,\omega(x)^{n+1-k}\,\lambda^k,
\]
which depends only on $\omega(x)$. By the Cayley--Hamilton theorem this polynomial annihilates $L_x$;
applying it to $x$ and using $L_x^kx=x^{k+1}$ gives
$\sum_{k=0}^{n+1}\,b_k\,\omega(x)^{n+1-k}\,x^{k+1}=0$. This is (T) with
$m=n+2$ and $a_j=b_{n+1-j}$, and the polynomial of this identity is
$X(X-1)\prod_{i=1}^n (X-\mu_i)$.
\end{proof}

In the next lemma, $Q$ denotes an arbitrary polynomial, not necessarily
the polynomial $Q$ of Definition~\ref{def:principal-train}, which is one
particular element of $I$.

\begin{lemma}[rank criterion]\label{lem:rank}
Let $A$ be a principal train algebra and
\[
I=\{\,Q\in\K[X]:\ Q(M_x)\,d(x)=0\ \text{for all }x\in\Ho\,\}.
\]
\begin{enumerate}[label=(\roman*)]
\item $I$ is a nonzero ideal of $\K[X]$.
\item If $Q\in I$ is monic, then $A$ satisfies {\rm(T)} with train polynomial $X(X-1)Q(X)$.
\item The rank of $A$ is $\deg Q_0+2$, where $Q_0$ is the monic generator of $I$. Consequently, if $Q\in I$ is monic and $Q/\pi\notin I$ for every irreducible factor $\pi$ of $Q$ in $\K[X]$, then the rank of $A$ is $\deg Q+2$.
\end{enumerate}
\end{lemma}

\begin{proof}
(i) $I$ is a subspace of $\K[X]$ stable under multiplication by $X$, since
$(XQ)(M_x)d(x)=M_x\,Q(M_x)d(x)=0$ whenever $Q\in I$. Hence $I$ is an ideal. It is nonzero
because, in view of Lemma~\ref{lem:train}, the polynomial $Q$ attached to (T)
belongs to $I$.

(ii) Write $Q=\sum_jq_jX^j$ and $X(X-1)Q=\sum_{k=1}^mf_kX^k$, with $m=\deg Q+2$ and $f_m=1$. By the first formula of Lemma~\ref{lem:train}, $x^{j+2}-x^{j+1}=M_x^{\,j}d(x)$, hence $\sum_kf_kx^k=\sum_jq_j(x^{j+2}-x^{j+1})=Q(M_x)d(x)=0$ for $x\in\Ho$ (because $X(X-1)X^j=X^{j+2}-X^{j+1}$). Put $F(x)=\sum_kf_k\,\omega(x)^{m-k}x^k$ for $x\in A$. If $\omega(x)=\alpha\neq0$, then $x/\alpha\in\Ho$ and, principal powers being homogeneous, $F(x)=\alpha^mF(x/\alpha)=0$. Thus the polynomial map $F\colon A\to A$ vanishes on the nonempty Zariski open
set $\{\omega\ne0\}$. As $\K$ is infinite, this set is dense, so $F$
vanishes on all of $A$. This is exactly (T).

(iii) If (T) holds with degree $m$, Lemma~\ref{lem:train} gives a monic polynomial of degree $m-2$ in $I$, so $\deg Q_0\le m-2$. By (ii), $Q_0$ gives an identity of degree $\deg Q_0+2$. Hence the rank is $\deg Q_0+2$. For the last assertion, $Q_0$ divides $Q$
because $Q\in I=(Q_0)$. Now, if $Q_0\ne Q$, the nonconstant polynomial $Q/Q_0$
has an irreducible factor $\pi$, so $Q_0$ divides $Q/\pi$ and therefore
$Q/\pi\in I$. This contradicts the hypothesis, whence $Q_0=Q$.
\end{proof}

In practice, one proves $Q/\pi\notin I$ by exhibiting a single $x\in\Ho$ with $(Q/\pi)(M_x)\,d(x)\neq0$.

\subsection{The weight-zero ideal in dimension at most three}\label{sec:N}

\begin{lemma}\label{lem:types}
Assume $n\le3$. Then $N$ is of exactly one of the following types:
\begin{enumerate}[label=(\roman*)]
\item $N^2=0$;
\item $N^2=\K z_0$ with $z_0N=0$; namely, $uv=\varphi(u,v)z_0$ for a nonzero symmetric bilinear form $\varphi$, and $\Ann(N)=\operatorname{rad}\varphi$;
\item $n=3$ and $N$ has a basis $a,a^2,a^3$ with $aa=a^2$, $aa^2=a^3$, $a^2a^2=\gamma a^3$ for some $\gamma\in\{0,1\}$, all other products of basis vectors being zero; then $\Ann(N)=\K a^3$.
\end{enumerate}
In every case $\Lambda_u$ is nilpotent, hence $\tr\Lambda_u=0$, for all $u\in N$.
\end{lemma}

\begin{proof}
By Lemma~\ref{lem:nil}, $u^{n+1}=0$ for all $u\in N$. Since $\K$ is
infinite, this identity holds in $N\otimes L$ for every extension $L/\K$
(that is, it holds strictly), so the classification of \cite{EL07}
applies to $N$: it concerns commutative algebras over fields of
characteristic different from~$2$, with the same principal powers $u^{k+1}=u^ku$
as here.

\emph{Case 1: $u^3=0$ for all $u\in N$.} If $u^2=0$ for all $u$, then $2uv=(u+v)^2-u^2-v^2=0$, so $N^2=0$: type~(i). Otherwise $N$ is a commutative right-nilalgebra of right-nilindex~$3$ and dimension at most~$3$, and \cite[Th.~1]{EL07} gives $N^2N=0$, i.e.\ $N^2\subseteq\Ann(N)$. Then $N^2\ne N$ (otherwise $N=N^2=N^2N=0$). Choose a complement $V$ with $N=V\oplus N^2$; since $N^2$ annihilates $N$, we get $N^2=V\cdot V$. If $\dim N^2\ge2$, then $n=3$ and $\dim V=1$, so $N^2=V\cdot V$ has dimension at most~$1$, a contradiction. Hence $\dim N^2\le1$, and since $N^2\ne0$ in the present case, we get $N^2=\K z_0$ with $z_0N=0$ (recall $N^2\subseteq\Ann(N)$), and $uv=\varphi(u,v)\,z_0$ for a nonzero symmetric bilinear form $\varphi$, so $\Ann(N)=\operatorname{rad}\varphi$: type~(ii).

\emph{Case 2: $a^3\ne0$ for some $a\in N$.} By Lemma~\ref{lem:nil}, $a^{n+1}=0$; together with $a^3\neq 0$ this forces $n\ge 3$, hence $n=3$. Then $N$ is a $3$-dimensional commutative algebra satisfying $x^4=0$ strictly and containing an element with $a^3\neq0$. If $\lambda_1a+\lambda_2a^2+\lambda_3a^3=0$, applying $L_a^2$ and then $L_a$
(recall $a^4=0\ne a^3$) gives $\lambda_1=\lambda_2=\lambda_3=0$; so
$(a,a^2,a^3)$ is a basis of $N$, as $n=3$.
It follows from \cite[Th.~2 and Table~1]{EL07} that there is a basis $a,a^2,a^3$ of $N$ with $aa=a^2$, $aa^2=a^3$, $a^2a^2=\gamma a^3$ ($\gamma\in\{0,1\}$) and all other products of basis vectors zero: type~(iii). If $z=\alpha a+\beta a^2+\beta'a^3$ satisfies $za=\alpha a^2+\beta a^3=0$, then $\alpha=\beta=0$. Conversely, $a^3N=0$ by the table, so $\Ann(N)=\K a^3$.

\emph{The types are exclusive.} Type~(i) has $N^2=0$; in type~(ii) $\dim N^2=1$ and $u^3=0$ for all $u$ (since $u^2\in\K z_0$ and $z_0N=0$); in type~(iii) $a^3\ne0$.

\emph{The last assertion.} In type~(i), $\Lambda_u=0$. In type~(ii), $\Lambda_uN\subseteq\K z_0$ and $\Lambda_uz_0=0$, so $\Lambda_u^2=0$. 
In type~(iii), $\Lambda_u$ is strictly upper triangular in the basis $(a^3,a^2,a)$ (it raises the degree in $a$, that is, it sends $a^k$ to a combination of $a^l$ with $l>k$). 
In every case, $\Lambda_u$ is nilpotent, hence $\tr\Lambda_u=0$.
\end{proof}

\subsection{The key lemma}\label{sec:key}

As usual, we assume $n=\dim N\le3$. The key lemma of this subsection is Lemma~\ref{lem:key}, which yields a one-dimensional ideal in $N$. Lemmas~\ref{lem:dichotomy} and~\ref{lem:det} are the tools for its proof.

\begin{lemma}\label{lem:dichotomy}
Assume $n\le3$. Then $\det(\lambda-M_x)=\det(\lambda-E)$ for all $x\in\Ho$.
\end{lemma}

\begin{proof}
Let $Q_0$ be the monic generator of the ideal $I$ of Lemma~\ref{lem:rank}, and $\delta=\deg Q_0$. We distinguish two cases.

\emph{Case $\delta\le1$.} 
Then $A$ has rank $\delta+2\le 3$ (Lemma~\ref{lem:rank}). By Etherington \cite{Eth40} (rank~$2$), \cite{Abr76} (rank~$3$, characteristic zero) and \cite[Th.~3.32]{WB80} (rank~$3$, characteristic different from~$2$), $A$ is special train. So $N$ is nilpotent and the right powers $N^{\langle k\rangle}$ are ideals of $A$. Let $x=e+u\in\Ho$. Then $E$ preserves each $N^{\langle k\rangle}$, because
$N^{\langle k\rangle}$ is an ideal of $A$. Moreover,
$\Lambda_uN^{\langle k\rangle}\subseteq N^{\langle k\rangle}N
=N^{\langle k+1\rangle}$, because $u\in N$. Hence $M_xv=ev+uv\equiv Ev \pmod{N^{\langle k+1\rangle}}$ for every $v\in N^{\langle k\rangle}$. So $M_x$ and $E$ induce the same operator on each quotient $N^{\langle k\rangle}/N^{\langle k+1\rangle}$. In a basis of $N$ adapted to the finite chain $N=N^{\langle1\rangle}\supseteq N^{\langle2\rangle}\supseteq\cdots\supseteq0$, their matrices are block triangular with the same diagonal blocks. Therefore $\det(\lambda-M_x)=\det(\lambda-E)$.

\emph{Case $\delta\ge2$.} For $x\in\Ho$ put $C(x)=\K[M_x]\,d(x)\subseteq N$, and let $\mu_x$ be the monic polynomial of least degree with $\mu_x(M_x)\,d(x)=0$. The space $C(x)$ is cyclic for $M_x$, with generator $d(x)$; so $\mu_x$ is
the characteristic polynomial of the restriction of $M_x$ to $C(x)$ and
$\deg\mu_x=\dim C(x)$. Moreover $\mu_x$ divides $Q_0$, because
$Q_0(M_x)d(x)=0$.

We identify $\Ho$ with $\K^n$ (choose a basis of $N$ and write $x=e+u$); the entries of $M_x=E+\Lambda_u$ and the coordinates of $d(x)$ are polynomial functions of $x=e+u$. For each of the finitely many monic proper divisors $p$ of $Q_0$ (the constant $1$ included), the set $S_p=\{x\in\Ho:\ p(M_x)\,d(x)=0\}$ is Zariski closed, as the common zero set of the coordinates of $p(M_x)d(x)$, and $S_p\ne H$, because $\deg p<\deg Q_0$ forces $p\notin
I$.
 Since the field $\K$ is infinite, a finite union of proper Zariski closed subsets of $\Ho\cong\K^n$ is proper (if $f_i\neq0$ vanishes on the $i$-th one, then $f_1\cdots f_r$ is a nonzero polynomial, hence does not vanish identically on $\K^n$, and it vanishes on the union); therefore
\[
U=\Ho\setminus\textstyle\bigcup_pS_p
\]
is a nonempty open subset of $\Ho$ in the Zariski topology. For $x\in U$, the divisor $\mu_x$ of $Q_0$ is not proper, so $\mu_x=Q_0$: the space $C(x)$ has dimension $\delta$, and $M_x|_{C(x)}$ has characteristic polynomial $Q_0$.

Let $x\in U$. Since $C(x)\subseteq N$ has dimension $\delta$, and $n\le3$, $\delta\ge2$, the quotient $N/C(x)$ has dimension $n-\delta\in\{0,1\}$. If $n=\delta$, then $\det(\lambda-M_x)=Q_0(\lambda)$. If $n=\delta+1$, write $Q_0=X^\delta+q_1X^{\delta-1}+\cdots$; the operator induced by $M_x$ on the line $N/C(x)$ is multiplication by
\[
\tr M_x-\tr\bigl(M_x|_{C(x)}\bigr)=\tr E+q_1,
\]
because $\tr M_x=\tr E+\tr\Lambda_u=\tr E$ by Lemma~\ref{lem:types}, and
$\tr\bigl(M_x|_{C(x)}\bigr)=-q_1$ is the sum of the roots of $Q_0$, the characteristic polynomial of $M_x|_{C(x)}$. Hence
\[
\det(\lambda-M_x)=Q_0(\lambda)\quad\text{or}\quad\det(\lambda-M_x)=Q_0(\lambda)\,\bigl(\lambda-\tr E-q_1\bigr),
\]
according as $n=\delta$ or $n=\delta+1$. In both cases this polynomial does not depend on $x\in U$. Each coefficient of $\det(\lambda-M_x)$ is a polynomial function of $x\in\Ho$ which is constant on the nonempty open set $U$. Since $\K$ is infinite, $U$ is dense in $\Ho\cong\K^n$ (if a polynomial $f$ vanishes on $U$, and $g\ne0$ is a polynomial vanishing on $\Ho\setminus U$, then $fg$ vanishes on $\K^n$, so $fg=0$ as a polynomial, hence $f=0$), so this coefficient is constant on the whole $\Ho$.
Since $M_e=E$, taking $x=e$ shows that  $\det(\lambda-M_x)=\det(\lambda - E)$ for all $x\in \Ho$, which implies the claim.
\end{proof}

\begin{remark}\label{rem:dichotomy}
The conclusion of Lemma~\ref{lem:dichotomy} holds if and only if $A$ is a train algebra in the sense of Lyubich. The implication from the Lyubich property to the equality is clear (take $x=e$
and $z\in H$). Conversely, assume the equality and let $z\in A$ with
$\omega(z)=\tau\ne0$. Write $z=\tau x$ with $x\in\Ho$. Then $L_z=\tau L_x$ and $\chi_{L_x}(\lambda)=(\lambda-1)\det(\lambda-M_x)=\chi_{L_e}(\lambda)$, so $\chi_{L_z}(\lambda)=\tau^{n+1}\chi_{L_e}(\lambda/\tau)$. Writing $\chi_{L_e}(\lambda)=\sum_kc_k\lambda^{n+1-k}$, the coefficient of $\lambda^{n+1-k}$ in $\chi_{L_z}$ is $c_k\,\omega(z)^k$ whenever $\omega(z)\neq0$. Since both sides are polynomial functions of $z$ and agree whenever $\omega(z)\neq 0$, they agree identically on $A$, because $\K$ is infinite. Since $n\leq 3$ means $\dim A\leq 4$, Lemma~\ref{lem:dichotomy} therefore says that \emph{every principal train algebra of dimension at most~$4$ is a train algebra in the sense of Lyubich}.
\end{remark}

\begin{lemma}[Trace identities from a constant determinant]\label{lem:det}
Let $Y\in\operatorname{End}(N)$ with $\det(\lambda-E-\tau Y)=\det(\lambda-E)$ for all $\lambda,\tau\in\K$. Then $\tr(E^jY)=0$ for all $j\ge0$, and $\tr(EY^2)=0$.
\end{lemma}

\begin{proof}
As $\K$ is infinite, the hypothesis is an identity in $\K[\lambda,\tau]$. Over the field $F=\K(\lambda)$ the matrix $\lambda-E$ is invertible (its determinant is a nonzero polynomial in $\lambda$); put $B=(\lambda-E)^{-1}Y$. Then $\det(I-\tau B)=\det(\lambda-E-\tau Y)/\det(\lambda-E)=1$ in $F[\tau]$. The coefficients of $\tau$ and $\tau^2$ in $\det(I-\tau B)$ are $-\tr B$ and $e_2(B)$, where $2e_2(B)=(\tr B)^2-\tr(B^2)$. Since $\det(I-\tau B)=1$, all coefficients of positive degree in $\tau$ vanish. Hence $\tr B=0$ and $\tr(B^2)=0$. In $\K((\lambda^{-1}))$ we have $(\lambda-E)^{-1}=\sum_{j\ge0}\lambda^{-j-1}E^j$, so
\[
\tr B=\sum_{j\ge0}\lambda^{-j-1}\tr(E^jY),\qquad \tr B^2=\sum_{i,j\ge0}\lambda^{-i-j-2}\tr(E^iYE^jY).
\]
The first identity gives $\tr(E^jY)=0$ for all $j$. In the second, the coefficient of $\lambda^{-3}$ is $\tr(EY^2)+\tr(YEY)$, which equals $2\tr(EY^2)$ by cyclicity of the trace, so $\tr(EY^2)=0$, as $\operatorname{char}\K\neq2$.
\end{proof}

\begin{lemma}[One-dimensional ideal]\label{lem:key}
Assume $n\le3$, $N\neq0$ and $\K$ algebraically closed. Then there is $z\in N\setminus\{0\}$ with $Nz=0$ and $ez\in\K z$. Consequently $\K z$ is an ideal of $A$.
\end{lemma}

\begin{proof}
The train identity makes the spectrum of $L_x|_N$ the same for all $x$ of weight one (Lemma~\ref{lem:dichotomy}). Expanding this equality in the direction of an element $u\in N$ gives trace identities (Lemma~\ref{lem:det}). These force $E$ to preserve a line in the annihilator of $N$, spanned by $z$. We now provide the details.

\emph{If $N^2=0$.} Then $Nz=0$ for every $z\in N$, so any eigenvector $z$ of $E$ (it exists since $\K$ is algebraically closed) works: $ez=Ez\in\K z$.

\emph{If $N^2\ne0$.} It follows from Lemma~\ref{lem:types} that $N$ is of type (ii) or (iii), and by Lemma~\ref{lem:dichotomy}, $\det(\lambda-M_x)=\det(\lambda-E)$ for all $x\in\Ho$. We treat the two types separately.

\emph{Type (ii).} For $u\in N$, the element $e+\tau u$ lies in $\Ho$ for every $\tau\in\K$, and $M_{e+\tau u}=E+\tau\Lambda_u$. So Lemma~\ref{lem:dichotomy} gives $\det(\lambda-E-\tau\Lambda_u)=\det(\lambda-E)$, and Lemma~\ref{lem:det} applies to $Y=\Lambda_u$. Here $E^j\Lambda_u$ is the map $v\mapsto\varphi(u,v)E^jz_0$, of rank at most one. Since the trace of $v\mapsto\psi(v)w$ is $\psi(w)$, we get
$\tr(E^j\Lambda_u)=\varphi(u,E^jz_0)$, and this vanishes by
Lemma~\ref{lem:det} for all $u\in N$ and  $j\geq 0$.
 This means $E^jz_0\in\operatorname{rad}\varphi=\Ann(N)$ for all $j$. So $V=\K[E]z_0$ is a nonzero $E$-invariant subspace of $\Ann(N)$ and contains an eigenvector $z$ of $E$; then $Nz=0$ and $ez=Ez\in\K z$.

\emph{Type (iii).} Use the basis $(u_1,u_2,u_3)=(a^3,a^2,a)$ of $N$, write $E=(\varepsilon_{ij})$ (the $j$-th column is the image of $u_j$), and let $U_{ij}$ be the matrix unit $u_j\mapsto u_i$; then $\tr(XU_{ij})=X_{ji}$. From the multiplication table of type~(iii),
\[
\Lambda_a=U_{12}+U_{23},\qquad \Lambda_{a^2}=U_{13}+\gamma U_{12},\qquad \Lambda_a^2=U_{13}.
\]
As in the previous case, Lemma~\ref{lem:det} applies to $Y=\Lambda_a$ and $Y=\Lambda_{a^2}$, and gives successively the following four relations: the first is the identity $\tr(EY^2)=0$ for $Y=\Lambda_a$ (note that $\Lambda_a^2=U_{13}$), and the other three are $\tr(E^jY)=0$ for $(j,Y)=(1,\Lambda_a)$, $(1,\Lambda_{a^2})$ and $(2,\Lambda_{a^2})$:
\[
\tr(E\Lambda_a^2)=\varepsilon_{31}=0,\qquad
\tr(E\Lambda_a)=\varepsilon_{21}+\varepsilon_{32}=0,\qquad
\tr(E\Lambda_{a^2})=\varepsilon_{31}+\gamma\varepsilon_{21}=\gamma\varepsilon_{21}=0,
\]
and, using $\varepsilon_{31}=0$, $\varepsilon_{32}=-\varepsilon_{21}$ and $\gamma\varepsilon_{21}=0$,
\[
\tr(E^2\Lambda_{a^2})=(E^2)_{31}+\gamma(E^2)_{21}=\varepsilon_{32}\varepsilon_{21}+\gamma\varepsilon_{21}(\varepsilon_{11}+\varepsilon_{22})=-\varepsilon_{21}^2=0 .
\]
Hence $\varepsilon_{21}=\varepsilon_{31}=0$, that is, the first column of $E$ is $(\varepsilon_{11},0,0)^T$, so
$Ea^3=\varepsilon_{11}a^3$. Then $z=a^3\in\Ann(N)$ satisfies $Nz=0$ and $Ez\in \K z$, as required.

\emph{The ideal.} If $Nz=0$ and $ez=\zeta z$, then for $a=\omega(a)e+v$ with $v\in N$ we get $az=\omega(a)\zeta z\in\K z$, so $\K z$ is an ideal of $A$.
\end{proof}

The hypothesis $\dim N\le3$ is sharp; see Remark~\ref{rem:keysharp}.

\section{Proofs of Theorems A, B and C}\label{sec:thmA}

\begin{proof}[Proof of Theorem~A]
The proof removes one dimension at a time. A canonical basis amounts to finding a line $\K z\subseteq N$ with $Nz=0$ and $ez\in\K z$, which is then an ideal of $A$; the quotient $A/\K z$ is again a principal train algebra with the same identity. The only real work is to produce $z$ when $\dim N\le3$, which is the content of Lemma~\ref{lem:key}. First, by Remark~\ref{rem:reduction}(a),(b), we may assume that $\K$ is algebraically closed, replacing $\K$ by $\Kb$. Indeed, $A\otimes\Kb$ is a principal train algebra of the same dimension, and a canonical basis of $A\otimes\Kb$ with $c_0=e\in A$ gives geneticity of $A$.

 We prove by induction on $\dim A$ the following claim: if $A$ is a principal
train algebra with $\dim A\le4$ over $\K$ (algebraically closed), then for
every $e\in \Ho$ there is a canonical basis $c_0=e,c_1,\dots,c_n$ of $A$,
where $n=\dim A-1$.

 If $\dim A =1$, then $N=0$ and $A=\K e$ with $e^2=e$, so $\{e\}$ is a canonical basis.

Now, let $\dim A >1$, so that $N\ne0$. Lemma~\ref{lem:key} gives $z\in N\setminus\{0\}$ with $Nz=0$ and $ez=\zeta z$, and $\K z$ is an ideal of $A$. The quotient $B=A/\K z$ is a baric algebra for the induced weight; as a homomorphic image
of $A$ it satisfies the same identity (T), and $\dim B=n<\dim A$. Note that
Lemma~\ref{lem:key} applies at each stage since $\dim N\le3$.
 By induction, $B$ has a canonical basis $\bar c_0=\bar e,\bar c_1,\dots,\bar c_{n-1}$. Choose lifts $c_i\in N$ of $\bar c_i$ ($1\le i\le n-1$), and put $c_0=e$ and $c_n=z$. This is a basis of $A$ with $\omega(c_0)=1$ and $c_1,\dots,c_n$ a basis of $N$. We check (G1)--(G3).
\begin{itemize}
\item For $0\le i,j\le n-1$, the product $c_ic_j$ in $A$ equals a lift of $\bar c_i\bar c_j$ plus a multiple of $c_n$. Its coordinates on $c_1,\dots,c_{n-1}$ are those in $B$, which satisfy (G1)--(G3) there. The coordinate on $c_n$ is not restricted by (G2) or (G3): the spans allowed
there always contain $c_n$, since $n\ge j$ and $n>\max(i,j)$ for $i,j\le
n-1$.

\item $c_0c_n=ez=\zeta c_n$ and $c_ic_n=0$ for $i\ge1$, since $Nz=0$; these satisfy (G2) and (G3).
\end{itemize}
So $c_0,\dots,c_n$ is a canonical basis of $A$ with $c_0=e$. This proves the claim, hence Theorem~A. Sharpness is Corollary~\ref{cor:least}(a) below.
\end{proof}

\begin{corollary}\label{cor:lyubich4}
Every commutative principal train algebra of dimension at most~$4$ over $\K$ is a train algebra in the sense of Lyubich.
\end{corollary}

\begin{proof}
By Theorem~A, there is an algebraic extension $L$ of $\K$ such that
$A\otimes L$ has a canonical basis $c_0,\dots,c_n$ with $c_0\in A$. Let $\lambda_{0jj}$ $(1\leq j\leq n)$ be the train roots of $A$, and let $F_j=\operatorname{span}\{c_j, \dots, c_n\}$ be the flag of this canonical basis.
Let $x\in A$ and put $v=x-\omega(x)c_0$. Since $c_0\in A$ and $\omega(c_0)=1$, we have $v\in A$ and $\omega(v)=0$, that is, $v\in N$. By (G2), $c_0c_j=\lambda_{0jj}\,c_j+f_j$ with $f_j\in F_{j+1}$, and $vc_j\in F_{j+1}$ by \eqref{eq:flag}, because $v\in N$. Hence 
\[xc_j=\omega(x)\,c_0c_j+vc_j\equiv
\omega(x)\,\lambda_{0jj}\,c_j\pmod{F_{j+1}}\,\,\, (1\leq j\leq n).\] 
It follows that $L_x$ preserves the flag $A\supset N=F_1\supset F_2\supset\dots \supset F_{n+1}=0$; it induces on $A/N$ the multiplication by $\omega(x)$, and on each line  $F_j/F_{j+1}$ the multiplication by $\omega(x)\lambda_{0jj}$. Computing the determinant in a basis adapted to this flag, we obtain
\[
\chi_{L_x}(\lambda)=\bigl(\lambda-\omega(x)\bigr)\prod_{j=1}^n\bigl(\lambda-\lambda_{0jj}\,\omega(x)\bigr).
\]
This polynomial depends only on $\omega(x)$. Moreover, the characteristic polynomial of $L_x$ is the same over $\K$ and over $L$, since it is the determinant of the same matrix. Hence $A$ is a train algebra in the sense of Lyubich.
\end{proof}

\begin{remark} We point out that
Corollary~\ref{cor:lyubich4} also follows directly from Lemma~\ref{lem:dichotomy} and Remark~\ref{rem:dichotomy}, whose proofs do not use Theorem~A. The proof above, however, provides the explicit formula for $\chi_{L_x}$ in terms of the train roots of $A$.
\end{remark}

\begin{proof}[Proof of Theorem~B]
According to Remark~\ref{rem:reduction}(c), the property can be checked over $\Kb$, so let $\K$ be algebraically closed. Here $n\le2$, so $u^3=0$ for all $u\in N$ by Lemma~\ref{lem:nil}, and $N$ is of type (i) or (ii) (type (iii) needs $n=3$).

If $N^2=0$, then $N^{\langle2\rangle}=0$, so $N$ is nilpotent and $N^{\langle1\rangle}=N$ is an ideal: $A$ is special train.

Otherwise $N^2\ne0$, and then $n=2$. Indeed, $n=1$ would give $u^2=0$ for every $u\in N$ (Lemma~\ref{lem:nil}: $u^{n+1}=u^2=0$), hence $N^2=0$ by
polarization, contrary to $N^2\ne0$.
 So $N$ is of type (ii), $N^{\langle2\rangle}=N^2=\K z_0$ and $N^{\langle3\rangle}=z_0N=0$; thus $N$ is nilpotent. It remains to see that $N^{\langle2\rangle}=\K z_0$ is an ideal of $A$. The annihilator $\Ann(N)=\operatorname{rad}\varphi$ is a proper subspace of $N$
(since $\varphi\ne0$) containing $z_0\ne0$; as $\dim N=2$, it is a line, so $\Ann(N)=\K z_0$.
 Lemma~\ref{lem:key} gives $z\in N\setminus\{0\}$ with $Nz=0$ and $ez\in\K z$, so $z\in\Ann(N)=\K z_0$; hence $\K z_0=\K z$ is an ideal. Sharpness is Corollary~\ref{cor:least}(b) below.
\end{proof}

\begin{proof}[Proof of Theorem~C]
Here the train identity is used only through Lemma~\ref{lem:nil}: every element of $N$ has right-nilindex at most $\dim N+1$. The statement is then a transfer to $N$ of the classical nilpotency theorems for commutative nilalgebras of low dimension; Suttles's algebra, of dimension $5$, shows that the condition $\dim N\le4$ cannot be relaxed.
Using Remark~\ref{rem:reduction}(c), we may assume $\K=\Kb$. By Lemma~\ref{lem:nil}, $N$ is a commutative right-nilalgebra of dimension at most~$4$ (because $\dim A\le5$) with $u^5=0$ for all $u\in N$ (because $\dim N\le4$). Since $\K$ is infinite, this identity holds together with all its linearizations. The results \cite{GM75}, \cite{EL07} and \cite{EL08} quoted below are stated over fields of characteristic different from~$2$, which is our standing assumption. In these results, ``nilpotent'' means that every product of sufficiently many elements vanishes, whatever the bracketing. This implies nilpotency of the right powers, the only notion used here. 
We distinguish two cases, according to whether $u^4=0$ for all $u\in N$ or not.

\smallskip
\noindent\emph{Case A: $u^4=0$ for all $u\in N$.} There are two subcases.
\begin{enumerate}[label=(A\arabic*)]
\item \emph{$u^3=0$ for all $u\in N$.}
\begin{enumerate}[label=(\alph*)]
\item If $u^2=0$ for all $u\in N$, then $2uv=(u+v)^2-u^2-v^2=0$, so $N^2=0$ and $N$ is nilpotent.
\item If $u^2\ne0$ for some $u\in N$, then $N$ has right-nilindex exactly~$3$ and dimension at most~$4$, so $N$ is nilpotent by \cite[Th.~1]{EL07}.
\end{enumerate}

\item \emph{$u^3\ne0$ for some $u\in N$.} Then $u,u^2,u^3$ are linearly independent. Indeed, suppose $\lambda_1u+\lambda_2u^2+\lambda_3u^3=0$. Applying $L_u^2$ and using $u^4=0$, we get $\lambda_1u^3=0$, so $\lambda_1=0$. Applying $L_u$ to the remaining relation gives $\lambda_2u^3=0$, so $\lambda_2=0$, and then $\lambda_3=0$. Hence $\dim N\in\{3,4\}$.

\begin{enumerate}[label=(\alph*)]
\item If $\dim N=3$, then $N$ is nilpotent by \cite[Th.~2]{EL07}.
\item If $\dim N=4$ and $N$ is not power-associative, then $N$ is nilpotent by \cite[Th.~3]{EL07}.
\item If $\dim N=4$ and $N$ is power-associative, then $N$ is nilpotent by \cite{GM75}.
\end{enumerate}
\end{enumerate}

\smallskip
\noindent\emph{Case B: $u^4\ne0$ for some $u\in N$.} Then $u,u^2,u^3,u^4$ are linearly independent (same argument as in (A2), now using $u^5=0$ instead of $u^4=0$), so $\dim N=4$, and $N$ has right-nilindex exactly~$5$. Thus $N$ is nilpotent by \cite[Th.~1]{EL08}, whose hypotheses are exactly $\dim N=4$, $\operatorname{char}\K\ne2$, $x^5=0$ strictly and $y^4\ne0$ for some $y$.

Sharpness is Corollary~\ref{cor:least}(c) below.
\end{proof}

\begin{remark}[on the statements attributed to Abraham]\label{rem:Ouattara}
Theorem~A establishes the statement of \cite[remark~(i)]{Hol88}. As noted in the Introduction, this statement is not contained in \cite{Abr76}. On the other hand, the assertion of \cite[\S3]{Oua91} that every principal train algebra of dimension at most~$4$ is special train is shown to be false by the algebras $A_4(\mu)$ of Proposition~\ref{prop:A4}; the correct bound is Theorem~B. Ouattara's result in \cite[Th.~3.1]{Oua91}, however, concerns Bernstein algebras which are principal train algebras, and in a Bernstein algebra the right powers $N^{\langle k\rangle}$ of $N$ are always ideals \cite[Th.~3.5.6]{Lyu92}; see also \cite[p.~78]{MO95}. For a Bernstein algebra which is also a principal train algebra, nilpotency of $N$ alone yields the special train property. By Theorem~C, this nilpotency holds whenever $\dim A\le5$; for $\dim A\le4$ it is also read off directly from the multiplication tables of the three types of Lemma~\ref{lem:types}. Thus Theorem~C recovers Ouattara's theorem \cite[Th.~3.1]{Oua91}. Only the general statement quoted in \cite[\S3]{Oua91} fails. The algebras $A_4(\mu)$ of Proposition~\ref{prop:A4} show this. They are not Bernstein algebras, since $N^{\langle2\rangle}$ is not an ideal of $A_4(\mu)$ (Proposition~\ref{prop:A4}(iv)).
\end{remark}

\section{The examples}\label{sec:examples}
This section contains the examples. We look for algebras in which the characteristic polynomials of the $L_x$ are as simple as possible, so that the train identity holds, but in which some composite $L_aL_b$ has a nonzero eigenvalue although one of its factors has weight zero. Such an eigenvalue is exactly what Lemma~\ref{lem:obstruction} forbids in a genetic algebra.

Unless said otherwise, $\operatorname{char}\K\ne2$ in this section, as throughout the paper.
In each example, $\omega$ is the coefficient of the first basis vector, and all unlisted products of basis vectors are zero. That $\omega$ is a homomorphism is immediate from the tables, or from Proposition~\ref{prop:ext1}(i) when the algebra is built as a baric extension. For $x$ of weight $\alpha$ we write $M=L_x|_N$. 
The train identity and the Lyubich property come from Lemma~\ref{lem:charpoly}, the rank from Lemma~\ref{lem:rank}, and non-geneticity from Lemma~\ref{lem:obstruction}. Recall that, for $x$ of weight one, $d(x)=x^2-x\in N$, that $x^{k+1}-x^k=M_x^{k-1}d(x)$ (Lemma~\ref{lem:train}), and that the rank is $\deg Q_0+2$, where $Q_0$ is the monic polynomial of least degree with $Q_0(M_x)d(x)=0$ for all $x$ of weight~$1$ (Lemma~\ref{lem:rank}).

\subsection{A four-dimensional genetic algebra which is not special train}

\begin{proposition}\label{prop:A4}
Let $\mu\in \K{}$, and let $A_4(\mu)$ be the algebra with basis $e,w,z,y$ and multiplication given by $e^2=e+w$, $ew=\mu w$, $ez=y$, $w^2=z$, all other products of basis vectors being zero. Then:
\begin{enumerate}
\item[(i)] $A_4(\mu)$ is generated by $e$;
\item[(ii)] $\chi_{L_x}(\lambda)=(\lambda-\alpha)\lambda^2(\lambda-\alpha\mu)$ for $x$ of weight $\alpha$; hence $A_4(\mu)$ is a train algebra in the sense of Lyubich and satisfies $x^5-(1+\mu)\omega(x)x^4+\mu\,\omega(x)^2x^3=0$;
\item[(iii)] the rank of $A_4(\mu)$ is exactly $5$, for every $\mu$;
\item[(iv)] $A_4(\mu)$ is genetic and not special train;
\item[(v)] the algebras $\left(A_4(\mu)\right)$ are pairwise non-isomorphic;
\item[(vi)] the weight-zero ideal $N=\langle w,z,y\rangle$ is power-associative
(indeed $x^3=0$ for all $x\in N$), whereas $A_4(\mu)$ is not power-associative,
for every $\mu\in\K$.
\end{enumerate}
\end{proposition}
\begin{proof}
(i) $w=e^2-e$, $z=w^2$, $y=ez$.

(ii) For $x=\alpha e+\beta w+\gamma z+\delta y$, the operator $M$ is given in the basis $(y,z,w)$ by $y\mapsto0$, $z\mapsto\alpha y$, $w\mapsto\alpha\mu w+\beta z$:  it is triangular with diagonal $(0,0,\alpha\mu)$, so its
characteristic polynomial is
$\lambda^2(\lambda-\alpha\mu)$. Lemma~\ref{lem:charpoly}
with $(\mu_1,\mu_2,\mu_3)=(0,0,\mu)$ then gives the claim.

(iii) In view of (ii) and the Cayley--Hamilton theorem, $Q=X^2(X-\mu)$ lies in the ideal $I$ of Lemma~\ref{lem:rank}. According to Lemma~\ref{lem:rank}(iii) we must check that $Q/\pi\notin I$ for each irreducible factor $\pi$ of $Q$.

\emph{Case $\mu=0$.} Then $Q=X^3$ has the single factor $X$, so it suffices to show $X^2\notin I$. Select $x=e-w$: then $d(x)=2w+z$ and $M_x:w\mapsto-z$, $z\mapsto y$, $y\mapsto0$, so that $M_x^2d(x)=-2y\ne0$.

\emph{Case $\mu\ne0$.} The irreducible factors of $Q$ are $X$ and $X-\mu$, so we must show $X^2\notin I$ and $X(X-\mu)\notin I$. Choose $x=e+w$: then $d(x)=2\mu w+z$ and $M_x:w\mapsto\mu w+z$, $z\mapsto y$, $y\mapsto0$, so that $M_x^2d(x)=2\mu(\mu^2w+\mu z+y)\ne0$ and $M_x(M_x-\mu)d(x)=\mu y\ne0$.

(iv) The basis $(c_0,c_1,c_2,c_3)=(e,w,z,y)$ is canonical: $c_0^2=c_0+c_1$, $c_0c_1=\mu c_1$, $c_0c_2=c_3$, $c_1c_1=c_2$. The canonical basis shows that $A_4(\mu)$ is genetic. On the other hand, $N$ is nilpotent with $N^{\langle2\rangle}=\K{}z$ and $zN=0$, but $ez=y\notin \K{}z$; thus $N^{\langle2\rangle}$ is not an ideal and $A_4(\mu)$ is not special train.

(v) By (ii) and (iii), the principal train polynomial
of $A_4(\mu)$ is
$P_\mu(X)=X^3(X-1)(X-\mu)$.
If $A_4(\mu)$ and $A_4(\mu')$ are isomorphic,
then, by the uniqueness of the weight homomorphism,
their principal train polynomials coincide. Canceling
the common factor $X^3(X-1)$ gives $\mu=\mu'$.

(vi) In $N$ the only nonzero product of basis vectors is $w^2=z$. Hence
$x^2=a^2z$ and $x^3=x^2x=0$ for $x=aw+bz+cy\in N$, so $N$ is
power-associative. In fact, $N^2=\K z$ and $zN=0$, so $(n_1n_2)n_3=0=n_1(n_2n_3)$ for all $n_1, n_2, n_3\in N$. Thus 
$N$ is a commutative associative (nilpotent) algebra, and hence a special Jordan algebra.
On the other hand, $e^3=e+(1+\mu)w$ and
$e^4=e+(1+\mu+\mu^2)w$, while $(e^2)^2=(e+w)^2=e+(1+2\mu)w+z$. Thus
\[
(e^2)^2-e^4=(\mu-\mu^2)\,w+z\neq0 .
\]
It follows that, for every $\mu\in\K$, the algebra $A_4(\mu)$ is not power-associative.
\end{proof}

\subsection{Suttles's algebra}\label{ssec:Suttles}
Let $\mathfrak S$ have basis $s,t,p,q,r$ and nonzero products
\begin{equation}\tag{3}
sq=p,\quad sr=-q,\quad tp=q,\quad tq=r.
\end{equation}
This is Suttles's algebra \cite{Sut72}, the classical counterexample to Albert's conjecture that finite-dimensional commutative power-associative nilalgebras are nilpotent. To compare directly with Abraham's table \cite[\S3]{Abr76}, put $c_1=s+p$, $c_2=t$, $c_3=q$, $c_4=p$, $c_5=r$; this change of basis is invertible ($s=c_1-c_4$), and in the new basis the nonzero products are exactly $c_1c_2=c_3$, $c_1c_3=c_4$, $c_1c_5=-c_3$, $c_2c_3=c_5$, $c_2c_4=c_3$, matching \cite{Abr76}.

\begin{proposition}\label{prop:Suttles}
Let $W=\operatorname{span}\{p,q,r\}\subset \mathfrak S$. Then:
\begin{enumerate}
\item[(i)] $\mathfrak S^2=W$, $W^2=0$, and $W\mathfrak S=W$; in particular, $\mathfrak S$ is solvable;
\item[(ii)] $\mathfrak S$ is power-associative, of right-nilindex exactly $4$;
\item[(iii)] $(L_u|_{\mathfrak S})^4=0$ for every $u\in \mathfrak S$, and this exponent cannot be lowered;
\item[(iv)] $L_sL_t(p)=p$, so $\mathfrak S$ is not nilpotent.
\end{enumerate}
\end{proposition}

\begin{proof}
(i) By (3), the product of two basis vectors is either $0$ or one of $p,q,r$, and $p=sq$, $q=tp$, $r=tq$; so $\mathfrak S^2=W$ and $W\mathfrak S=W$, and all products of two elements of $W$ vanish. Hence $(\mathfrak S^2)^2=W^2=0$, so $\mathfrak S$ is solvable. Next, for $u=\beta s+\gamma t+v$ with $v\in W$, the restriction of $L_u$ to $W$ is, in the basis $(p,q,r)$,
\[
M(\beta,\gamma)=\begin{pmatrix}0&\beta&0\\ \gamma&0&-\beta\\ 0&\gamma&0\end{pmatrix}.
\]
Its trace is $0$, its principal $2\times2$ minors are
$-\beta\gamma$, $0$ and $\beta\gamma$ (with sum $0$), and
its determinant is $0$. Hence its characteristic polynomial
is $\lambda^3$, and $M(\beta,\gamma)^3=0$ by the
Cayley--Hamilton theorem.

(ii) Put $v_0=\beta s+\gamma t$; since $v_0^2=v^2=0$ and $v_0v=M(\beta,\gamma)v$, one has $u^2=2Mv$, $u^3=2M^2v$, $u^4=2M^3v=0$, where $M=M(\beta,\gamma)$. For $u=s+t+p$ one has $u^2=2q$ and $u^3=2(p+r)\ne0$, so the right-nilindex is exactly $4$. The span of $u,u^2,u^3$ is closed under multiplication: a product of two powers of exponent at least $2$ vanishes, since both factors belong to $W$ and $W^2=0$; a product $u\cdot u^k$ is the principal power $u^{k+1}$ (it is $u^3$ for $k=2$ and $u^4=0$ for $k=3$). Therefore $X\mapsto u$ defines a surjective algebra homomorphism from the associative algebra $X\K[X]/(X^4)$ onto $\langle u\rangle_{\rm alg}$, which is thus associative; since $u$ was arbitrary, $\mathfrak S$ is power-associative.

(iii) $L_u$ maps $\mathfrak S$ into $\mathfrak S^2=W$, and $M(\beta,\gamma)^3=0$ on $W$; hence $(L_u|_{\mathfrak S})^4=0$. For $u=s+q$, we have $L_ut=r$, $L_u^2t=-q$ and $L_u^3t=-p\ne0$, so $(L_u|_{\mathfrak S})^3\ne0$.

(iv) $L_sL_t(p)=s(tp)=sq=p$, so $(L_sL_t)^kp=p\ne0$ for every $k$: arbitrarily long products of left multiplications do not vanish, and $\mathfrak S$ is not nilpotent.
\end{proof}

The properties of $\mathfrak S$ in Proposition~\ref{prop:Suttles} belong to  Suttles's classical example; the choice of extension in the next subsection is what yields a monogenic train algebra.

\subsection{A six-dimensional monogenic counterexample}
We apply Proposition~\ref{prop:ext1} to $\mathcal N=\mathfrak S$ (as in \S\ref{ssec:Suttles}), with $u=s+p$ and $D$ defined by $D(s)=t$, $D(t)=D(p)=D(q)=D(r)=0$.

\begin{theorem}\label{thm:A6}
Let $A_6=\K{}e\oplus\mathfrak S$ be the resulting algebra; explicitly, $A_6$ has basis $e,s,t,p,q,r$ with
\[
e^2=e+s+p,\quad es=t,\quad sq=p,\quad sr=-q,\quad tp=q,\quad tq=r.
\]
Then $A_6$ is generated by $e$, satisfies $x^7=\omega(x)x^6$ and has rank exactly $7$. It is a train algebra in the sense of Lyubich, and its weight-zero ideal is isomorphic to Suttles's algebra, hence power-associative but not nilpotent. However, $A_6$ itself is neither power-associative nor genetic, over $\K{}$ or over any algebraic extension of $\K{}$.
\end{theorem}
\begin{proof}
\emph{Generation.} Put $h=e^2-e=s+p$. Then $t=eh$, $q=ht$, $p=hq$, $s=h-p$ and
$r=tq$, each obtained from elements already produced.

\emph{Characteristic polynomial and train identity.} The space $W=\operatorname{span}\{p,q,r\}$ is an ideal of $A_6$ ($eW=0$ and $NW\subseteq W$). For $x=\alpha e+\beta s+\gamma t+\delta p+\eta q+\zeta r$, the operator $M$ acts on $W$ by $p\mapsto\gamma q$, $q\mapsto\beta p+\gamma r$, $r\mapsto-\beta q$, that is, by the nilpotent matrix $M(\beta,\gamma)$ of Proposition~\ref{prop:Suttles}; on $N/W$ it acts by $\bar s\mapsto\alpha\bar t$, $\bar t\mapsto0$. Hence $M$ is nilpotent and, as $\dim N=5$,
$\chi_{L_x}(\lambda)=(\lambda-\alpha)\lambda^5$.
Lemma~\ref{lem:charpoly} with $\mu_1=\dots=\mu_5=0$ gives
the Lyubich property and a train polynomial $X^6(X-1)$,
that is, $x^7=\omega(x)x^6$.

\emph{Rank.} Since $M_x^5=0$, $X^5\in I$. For $x=e-s+q$ one has $d(x)=2s-2t-p-q$ and $M_x:s\mapsto t+p$, $t\mapsto r$, $p\mapsto0$, $q\mapsto-p$, $r\mapsto q$, so
\[
M_xd=2t+3p-2r,\quad M_x^2d=-2q+2r,\quad M_x^3d=2p+2q,\quad M_x^4d=-2p\ne0.
\]
Thus $X^4\notin I$. Since $X^5\in I$ and $X$ is the only
irreducible factor of $X^5$, Lemma~\ref{lem:rank}(iii)
gives rank $5+2=7$. Equivalently, $x^6-x^5=M_x^4d(x)=-2p\ne0$.

\emph{Weight-zero ideal.} Since the product of $\mathfrak S$
is retained in the extension, $N$ has the multiplication
table (3), so Proposition~\ref{prop:Suttles} applies to it.

\emph{$A_6$ is not power-associative.} With $h=s+p$: $e^3=e+h+t=e^4$, as $eh=t$ and $et=0$; while $h^2=0$ gives $(e^2)^2=(e+h)^2=e+h+2t$. Hence $(e^2)^2-e^4=t\ne0$. This does not contradict Proposition~\ref{prop:Suttles}(ii), which concerns $\mathfrak S$ alone: power-associativity of the weight-zero ideal does not pass to the whole algebra.

\emph{$A_6$ is not genetic.} $L_sL_t(p)=p$ and $L_sL_t(q)=s(tq)=sr=-q$, so $L_sL_t$ has the nonzero eigenvalues $1$ and $-1$. Since $s,t\in N$, Lemma~\ref{lem:obstruction} applies with $a_1=s$, $a_2=t$, over $\K{}$ and over every algebraic extension of $\K{}$.
\end{proof}

\subsection{A family of five-dimensional monogenic counterexamples}
Replacing the six-dimensional algebra by a five-dimensional one with a nilpotent weight-zero ideal, and allowing a nonzero train root, gives a whole family. (In this subsection $n$ denotes a basis vector, not $\dim N$.)

\begin{theorem}\label{thm:A5}
Let $\varepsilon\in \K{}$ and let $A_5(\varepsilon)$ have basis $e,n,p,q,r$ with
\begin{equation}\tag{4}
e^2=e+n,\quad en=\varepsilon n+p,\quad ep=q,\quad eq=r,\quad nq=p,\quad nr=-q.
\end{equation}
Then $A_5(\varepsilon)$ is generated by $e$, satisfies
\[
x^6=(1+\varepsilon)\,\omega(x)\,x^5-\varepsilon\,\omega(x)^2x^4,
\]
and has rank exactly $6$. It is a train algebra in the sense of Lyubich, and its weight-zero ideal is nilpotent and power-associative. However, $A_5(\varepsilon)$ is not power-associative and is not genetic, over $\K{}$ or over any algebraic extension of $\K{}$. The algebras $A_5(\varepsilon)$, $\varepsilon\in \K{}$, are pairwise non-isomorphic. For $\varepsilon=0$ one obtains the algebra $A_5:=A_5(0)$.
\end{theorem}

\begin{proof}
\emph{Generation.} $n=e^2-e$, $p=en-\varepsilon n$, $q=ep$, $r=eq$.

\emph{Characteristic polynomial and train identity.} For $x=\alpha e+\beta n+\gamma p+\delta q+\zeta r$ one finds, with $M=L_x|_N$,
\[
M:\ n\mapsto\alpha\varepsilon\,n+(\alpha+\delta)p-\zeta q,\quad p\mapsto\alpha q,\quad q\mapsto\beta p+\alpha r,\quad r\mapsto-\beta q.
\]
Thus the space $W=\operatorname{span}\{p,q,r\}$ is $M$-invariant, $M$ acts on $N/W$ as multiplication by $\alpha\varepsilon$, and $M|_W=M(\beta,\alpha)$ is nilpotent (Proposition~\ref{prop:Suttles}). Hence $\chi_{L_x}(\lambda)=(\lambda-\alpha)(\lambda-\alpha\varepsilon)\lambda^3$, and Lemma~\ref{lem:charpoly}, with $(\mu_1,\dots,\mu_4)=(\varepsilon,0,0,0)$, provides the Lyubich property and the displayed identity, whose train polynomial is $X^4(X-1)(X-\varepsilon)$.

\emph{Rank.} $Q=X^3(X-\varepsilon)\in I$. For $x=e$ one has $d(e)=n$ and $M_e=E$, which acts by $n\mapsto\varepsilon n+p$, $p\mapsto q$, $q\mapsto r$, $r\mapsto0$, so $E^3n=\varepsilon^3n+\varepsilon^2p+\varepsilon q+r\neq0$; thus $X^3\notin I$. If $\varepsilon\ne0$, then $E^2(E-\varepsilon)n=E^2p=r\ne0$, hence $X^2(X-\varepsilon)\notin I$ (if $\varepsilon=0$, then $Q=X^4$ has the single irreducible factor $X$, and $X^3\notin I$ suffices). The rank is $6$ by Lemma~\ref{lem:rank}. Equivalently, $e^5-e^4=E^3n\ne0$.

\emph{Weight-zero ideal.} $N^{\langle2\rangle}=\operatorname{span}\{p,q\}$, $N^{\langle3\rangle}=\K{}p$, $N^{\langle4\rangle}=0$. For $u=\beta n+\gamma p+\delta q+\zeta r$ one has $u^2\in\operatorname{span}\{p,q\}$, $u^3\in \K{}p$, $u^4=0$, and all products $u^iu^j$ with $i,j\ge2$ vanish, because the product is zero on $\operatorname{span}\{p,q\}$; since
$u^{i+j}=0$ for $i+j\ge4$, these agree with $u^{i+j}$. The
cases $i=1$ or $j=1$ follow from the definition of principal powers
(using commutativity). Hence $u^iu^j=u^{i+j}$ for all
$i,j\ge1$, which is power-associativity of $N$.

\emph{Not power-associative.} $e^3=e+(1+\varepsilon)n+p$, $e^4=e+(1+\varepsilon+\varepsilon^2)n+(1+\varepsilon)p+q$ and $(e^2)^2=e+(1+2\varepsilon)n+2p$. So $e^4-(e^2)^2=(\varepsilon^2-\varepsilon)n+(\varepsilon-1)p+q\neq0$, since the coefficient of $q$ is $1$.

\emph{Not genetic.} $L_nL_e(p)=n(ep)=nq=p$ and $L_nL_e(q)=n(eq)=nr=-q$. Since $n\in N$, Lemma~\ref{lem:obstruction} applies with $a_1=n$, $a_2=e$.

\emph{Non-isomorphic.} Since the weight homomorphism of a principal train algebra is unique \cite[Cor.~3.6]{WB80}, any algebra isomorphism $\varphi:A_5(\varepsilon)\to A_5(\varepsilon')$ preserves weights. For $x$ of weight one in $A_5(\varepsilon)$ we have $L_{\varphi(x)}=\varphi L_x\varphi^{-1}$, so $L_x$ and $L_{\varphi(x)}$ have the same characteristic polynomial. Since $\varphi(x)$ has weight one in $A_5(\varepsilon')$, the computation above shows that these polynomials are $(\lambda-1)(\lambda-\varepsilon)\lambda^3$ and $(\lambda-1)(\lambda-\varepsilon')\lambda^3$ respectively. Canceling the common nonzero factor yields $\varepsilon=\varepsilon'$. Hence the algebras $A_5(\varepsilon)$, $\varepsilon\in\K{}$, are pairwise non-isomorphic.
\end{proof}

\begin{remark}
Every product $L_uL_v$ with $u,v\in N$ is nilpotent in $A_5(\varepsilon)$: $L_uL_v$ maps $A$ into $N^{\langle2\rangle}$, and maps $N^{\langle2\rangle}$ into $uN^{\langle3\rangle}=u\,\K p=0$, hence $(L_uL_v)^2=0$. The obstruction to geneticity in $A_5(\varepsilon)$ is therefore not visible on products of weight-zero factors alone: it requires a factor of weight one, which is why $L_nL_e$ is the relevant operator.
\end{remark}

\begin{remark}\label{rem:keysharp}
The hypothesis $\dim N\le3$ in Lemma~\ref{lem:key} cannot be weakened to $\dim N\le4$. In $A_5(\varepsilon)$, where $\dim N=4$, let $z=\beta n+\gamma p+\delta q+\zeta r\in N$. Then $nz=\delta p-\zeta q$ and $qz=\beta p$. So $Nz=0$ forces $\delta=\zeta=\beta=0$, i.e.\ $\{z\in N:Nz=0\}=\K{}p$, while $ep=q\notin \K{}p$; so $A_5(\varepsilon)$ has no one-dimensional ideal $\K{}z\subseteq N$ with $Nz=0$, for every $\varepsilon$. The algebras $A_4(\mu)$, $A_5(\varepsilon)$ and $A_6$ are all train algebras in the sense of Lyubich (Proposition~\ref{prop:A4} and Theorems~\ref{thm:A6}, \ref{thm:A5}), so all satisfy the conclusion of Lemma~\ref{lem:dichotomy} (the equality $\det(\lambda-M_x)=\det(\lambda-E)$). What distinguishes them is $\dim N$. For $A_4(\mu)$, where $\dim N=3$, the key lemma applies: the basis vector $y$ satisfies $Ny=0$ and $ey=0$, so $\K{}y$ is a one-dimensional ideal contained in $N$. 
For $A_5(\varepsilon)$ and $A_6$, where $\dim N=4$ and $5$, the hypothesis $\dim N\le3$ fails, but the conclusion of Lemma~\ref{lem:dichotomy} still holds, as noted above. The key lemma, however, fails: for $A_5(\varepsilon)$ this was shown above, and for $A_6$ already $Nz=0$ forces $z=0$, because $N=\mathfrak S$ (see the end of this section, where this is checked for Suttles's algebra). Thus the failure does not come from the equality of Lemma~\ref{lem:dichotomy} but from the passage from this equality to the existence of $z$, which uses $\dim N\le3$ through Lemma~\ref{lem:types}.

\end{remark}

\subsection{The algebra \texorpdfstring{$A_5$}{A5} inside \texorpdfstring{$A_6$}{A6}}\label{ssec:A5inA6}

\begin{proposition}\label{prop:inside}
In $A_6$, put $b=e+s$ and $S=\operatorname{span}\{b,t,p,q,r\}$ (here $S$ is not Suttles's algebra $\mathfrak S$). Then $S$ is a subalgebra, with nonzero products
\[
b^2=b+2t+p,\quad bq=p,\quad br=-q,\quad tp=q,\quad tq=r.
\]
If $\operatorname{char}\K{}\ne2$, $S$ is generated by $b$; if $\operatorname{char}\K{}\ne2,5$, then $S\cong A_5=A_5(0)$.
\end{proposition}
\begin{proof}
The products follow from the table of $A_6$; in particular $bt=bp=0$.

\emph{Generation.} With $g=b^2-b=2t+p$: $g^2=4q$, $p=bq$, $t=\tfrac12(g-p)$, $r=tq$.

\emph{Isomorphism.} Let $B'=\operatorname{span}\{t,p,q,r\}$. In $B'$ the only nonzero products of basis vectors are $tp=q$ and $tq=r$; hence, writing $u_t,u_p,u_q$ for coordinates,
\begin{equation}\tag{5}
uv=(u_tv_p+u_pv_t)\,q+(u_tv_q+u_qv_t)\,r\qquad(u,v\in B').
\end{equation}
Put $c=b+w$ with $w=3t+\tfrac{13}5p+\tfrac45q+\tfrac{37}5r$. For $v\in B'$, $cv=bv+wv$ gives
\[
ct=\tfrac{13}5q+\tfrac45r,\quad cp=3q,\quad cq=p+3r,\quad cr=-q,
\]
and, since $bw=\tfrac45p-\tfrac{37}5q$ and $w^2=\tfrac{78}5q+\tfrac{24}5r$, $c^2=b^2+2bw+w^2=c+n_1$ with $n_1=-t-\tfrac{13}5r$. Put $n_{k+1}=cn_k$; then
\[
n_2=-\tfrac45r,\quad n_3=\tfrac45q,\quad n_4=\tfrac45p+\tfrac{12}5r,\quad cn_4=0.
\]
The vectors $n_1,\dots,n_4$ are linearly independent ($t$ occurs only in $n_1$, $q$ only in $n_3$, $p$ only in $n_4$, and $n_2$ is a nonzero multiple of $r$), so $(c,n_1,\dots,n_4)$ is a basis of $S$. By (5), $n_1n_3=-\tfrac45r=n_2$ and $n_1n_4=-\tfrac45q=-n_3$, while all other products $n_in_j$ vanish, since $n_2,n_3,n_4$ have no $t$-coordinate and $n_1$ has neither a $p$- nor a $q$-coordinate. Thus the linear map $e\mapsto c$, $n\mapsto n_1$, $p\mapsto n_2$, $q\mapsto n_3$, $r\mapsto n_4$ sends a basis to a basis and carries the multiplication table (4) with $\varepsilon=0$ onto the products computed above; hence it is an isomorphism $A_5(0)\to S$.
\end{proof}

\begin{remark}\label{rem:parallel}
(a) This parallels Holgate's construction in \cite{Hol88}, where a five-dimensional non-genetic algebra is obtained as the subalgebra of Abraham's six-dimensional algebra generated by two elements; here one generator suffices, and Theorem~\ref{thm:A5} shows that this holds for a whole family of five-dimensional non-genetic algebras.

(b) The hypothesis $\operatorname{char}\K{}\ne5$ cannot be removed. More precisely, when $\operatorname{char}\K\ne2,5$ the subalgebra $S$ is
the only subalgebra of $A_6$ isomorphic to $A_5$, and in characteristic 
$5$ no subalgebra of $A_6$ is. Indeed, let $\varphi:A_5\to A_6$ be an injective homomorphism, with $\operatorname{char}\K{}\ne2$. The weight-zero ideal of $A_6$ is Suttles's algebra, which is nil, whereas $e\in A_5$ is not nilpotent ($\omega(e^k)=1$). Hence $\omega_{A_6}\circ\varphi\ne0$, and since the weight
of $A_5$ is unique, we must have
$\omega_{A_6}\circ\varphi=\omega_{A_5}$. So $c=\varphi(e)=e+\sigma s+Tt+Pp+\kappa q+Rr$ has weight $1$ and $\varphi(A_5)=\langle c\rangle$. Put $n_1=c^2-c$ and $n_{k+1}=cn_k$. Then $\varphi$ maps the basis $(e,n,p,q,r)$ of $A_5$ onto the basis $(c,n_1,n_2,n_3,n_4)$ of $\varphi(A_5)$ (because $n=e^2-e$, $p=en$, $q=ep$, $r=eq$ in $A_5$), and the relations $nq=p$, $nr=-q$, $n^2=0$ of $A_5$ give $n_1n_3=n_2$, $n_1n_4=-n_3$, $n_1^2=0$. We claim that $\sigma=1$. Indeed, $n_2=n_1n_3$ is a product of two elements of the weight-zero ideal, so $n_2\in N^2=W$. On the other hand, $c^2-c=(1-\sigma)s+(\text{terms in }\K{}t\oplus W)$, $cs\in t+W$ and $c(\K{}t\oplus W)\subseteq W$, so the $t$-coordinate of $n_2=c\,(c^2-c)$ is $1-\sigma$. Hence $\sigma=1$, and $c=b+Tt+Pp+\kappa q+Rr$. Requiring that $c,n_1,\dots,n_4$ satisfy the table of $A_5$ and be linearly independent forces

$$T=3,\qquad P=\tfrac{13}5,\qquad \kappa=\tfrac45,\qquad R=\tfrac{37}5 .$$

To see this, one finds $n_4=\kappa(T-2)(p+Tr)$, which must be nonzero since $c,n_1,\dots,n_4$ are linearly independent; hence $\kappa(T-2)\ne0$. The $q$-coordinate of $n_1n_4+n_3$ is $-\kappa(T-2)(T-3)$, so $T=3$. Then the $p$-coordinate of $n_1n_4+n_3$ is $R-4P+3$, so $R=4P-3$. With this value, the $p$-coordinate of $n_1n_3-n_2$ is $\kappa+2P-6$, so $\kappa=6-2P$. Finally, the $q$-coordinate of $n_1^2$ is $10P-26$, so $10P=26$. Since $10$ is invertible in $\K{}$ when $\operatorname{char}\K\ne2,5$, it follows that $P=\frac{13}5$, $\kappa=\frac45$, $R=\frac{37}5$.

If $\operatorname{char}\K{}=5$, then $10P=26$ is impossible, so $A_6$ contains no copy of $A_5$. If $\operatorname{char}\K{}\ne5$, then $\kappa=\frac45$, $c$ is the element of Proposition~\ref{prop:inside}, and $\varphi(A_5)=\langle c\rangle=S$.

(c) For $\varepsilon\ne0$, the algebra $A_5(\varepsilon)$ is isomorphic to no subalgebra of $A_6$, over any field. Indeed, let $\varphi:A_5(\varepsilon)\to A_6$ be an injective homomorphism. Suppose $\omega_{A_6}\circ\varphi=0$. Then $c=\varphi(e)\in N(A_6)$, so $\varphi(e^4)=c^4=0$, since $u^4=0$ for $u\in N(A_6)$. As $\varphi$ is injective, $e^4=0$, which is false because $\omega(e^4)=1$. Hence $\omega_{A_6}\circ\varphi\ne0$, so $\omega_{A_6}\circ\varphi=\omega_{A_5(\varepsilon)}$ by uniqueness of the weight homomorphism, and $c=\varphi(e)$ has weight $1$. The subspace $V=\varphi(A_5(\varepsilon))$ is
$L_c$-invariant, and the restriction of $L_c$ to it is
conjugate to $L_e$, so
$(\lambda-1)(\lambda-\varepsilon)\lambda^3$ divides
$\chi_{L_c}(\lambda)=(\lambda-1)\lambda^5$. Hence
$\varepsilon\in\{0,1\}$, and $\varepsilon=1$ is excluded
because $\lambda-1$ would then occur twice. Thus
$\varepsilon=0$, so $A_5=A_5(0)$ is the only member of the family which can embed in $A_6$. This is the precise sense in which the pair $A_5\subset A_6$ parallels Holgate's algebra inside Abraham's.
\end{remark}

\subsection{Minimal dimensions}
By Theorem~C, $A_6$ has the least possible dimension for a principal train algebra with non-nilpotent weight-zero ideal; unlike Abraham's unital six-dimensional algebra (Proposition~\ref{prop:exLyubich}), it is monogenic. A six-dimensional principal train algebra whose weight-zero ideal is neither power-associative nor nilpotent exists as well (see \cite{PZ2}), but we do not need it here.

\begin{corollary}\label{cor:least}
Over an infinite field of characteristic different from $2$:
\begin{enumerate}
\item[(a)] the least dimension of a principal train algebra which is not genetic is $5$, and it remains $5$ for monogenic algebras;
\item[(b)] the least dimension of a principal train algebra which is not special train is $4$, also for monogenic algebras;
\item[(c)] the least dimension of a principal train algebra with non-nilpotent weight-zero ideal is $6$, also for monogenic algebras.
\end{enumerate}
In particular, Holgate's assertion is false.
\end{corollary}
\begin{proof}
(a) By Theorem~A, every principal train algebra of dimension
at most~$4$ is genetic, while $A_5(\varepsilon)$
(Theorem~\ref{thm:A5}) is a monogenic non-genetic algebra
of dimension~$5$. Without monogenicity one may also use
\cite{Hol88}. (b) By Theorem~B, every principal train algebra of dimension at most~$3$ is special train, while the monogenic algebras $A_4(\mu)$ of
Proposition~\ref{prop:A4} are not. (c) By Theorem~C, every principal train algebra of dimension at most~$5$ has a nilpotent weight-zero ideal, while the monogenic algebra
$A_6$ (Theorem~\ref{thm:A6}) does not.
\end{proof}

\subsection{Comparison with the classical examples}\label{ssec:comparison}
Let $\mathfrak S$ be Suttles's algebra, with the basis $c_1,\dots,c_5$ of \S\ref{ssec:Suttles}, and put $U=\operatorname{span}\{c_1,c_2\}$ and $W=\operatorname{span}\{c_3,c_4,c_5\}$, so that $\mathfrak S^2=W$. Each of the classical examples is an instance of the construction of Proposition~\ref{prop:ext1}, namely $A=\K e\oplus\mathfrak S$ with $\mathcal N=\mathfrak S$ and $u=0$ (that is, $e^2=e$), or a subalgebra of such an instance. In this construction, the weight-zero ideal of $A$ is $\ker\omega=\mathcal N$, hence it is equal to $\mathfrak S$. The examples are the following:
\begin{itemize}
\item Abraham's unital algebra \cite{Abr76}: $D=\mathrm{id}$, i.e.\ $c_0$ is an identity element;
\item Abraham's idempotent algebra \cite{Abr76}: $D=\tfrac12\mathrm{id}$, i.e.\ $c_0^2=c_0$ and $c_0c_i=\tfrac12c_i$;
\item Holgate's algebra $B$ \cite{Hol88}: the subalgebra of Abraham's idempotent algebra generated by $c_0+c_1+c_5$ and $c_0+c_2$;
\item Ouattara's Bernstein algebra \cite[\S4]{Oua91}: $e^2=e$, $eU=0$ and $ew=\tfrac12w$ for $w\in W$, the Peirce decomposition of the idempotent $e$.
\end{itemize}
Abraham's construction, adjoining to a nilalgebra an idempotent which acts as a scalar, was studied in general by Guzzo \cite{Guz94}. Since $u=0$, Proposition~\ref{prop:ext1}(ii) gives $\langle c_0\rangle_{\rm alg}=\K{}c_0$: the idempotent alone does not generate these algebras, in contrast with $A_4(\mu)$, $A_5(\varepsilon)$, $A_6$, where $u\ne0$. For which pairs $(u,D)$ the extension $\K{}e\oplus N$ is monogenic is a natural question, which we do not pursue here.

Three of these algebras belong to a single family. Let $\K{}e\oplus\mathfrak S$ be the algebra of Proposition~\ref{prop:ext1} with $u=0$ and $D=\kappa_U\mathrm{id}_U\oplus\kappa_W\mathrm{id}_W$ (here $\mathfrak S=U\oplus W$ as a vector space, so this is
a well-defined endomorphism). Abraham's unital algebra, Abraham's idempotent algebra and Ouattara's algebra correspond to $(\kappa_U,\kappa_W)=(1,1)$, $(\tfrac12,\tfrac12)$ and $(0,\tfrac12)$ respectively, and Holgate's algebra $B$ is a subalgebra of the second one.

\begin{center}
\begin{tabular}{lcc}
algebra & $(\kappa_U,\kappa_W)$ & rank\\ \hline
Abraham, unital & $(1,1)$ & $5$\\
Abraham, idempotent & $(\tfrac12,\tfrac12)$ & $4$\\
Ouattara & $(0,\tfrac12)$ & $5$
\end{tabular}
\end{center}

\begin{lemma}\label{lem:constr}
Let $A=\K{}e\oplus\mathfrak S$ be the algebra just described, with $u=0$ and $D=\kappa_U\mathrm{id}_U\oplus\kappa_W\mathrm{id}_W$, and let $x=\alpha e+\nu$ with $\nu\in N$.
\begin{enumerate}
\item[(i)] $\chi_{L_x}(\lambda)=(\lambda-\alpha)(\lambda-\alpha\kappa_U)^2(\lambda-\alpha\kappa_W)^3$.
\item[(ii)] If $\kappa_U=\kappa_W=\kappa$ and $\alpha=1$, then $d(x)=(2\kappa-1)\nu+\nu^2$, $M_x-\kappa=L_\nu|_N$, and $(M_x-\kappa)^kd(x)=(2\kappa-1)\nu^{k+1}+\nu^{k+2}$ for all $k\ge0$.
\end{enumerate}
\end{lemma}

\begin{proof}
(i) Write $\nu=y+w$ with $y\in U$, $w\in W$. For $m\in N$ we have $L_xm=\alpha Dm+\nu m$ with $\nu m\in
N^2=W$; so $L_x$ acts as $\alpha$ on $A/N$ and as
$\alpha\kappa_U$ on $N/W\cong U$. On $W$, since $W^2=0$, $L_xw'=\alpha\kappa_Ww'+yw'$, and $L_y|_W$ is the nilpotent matrix $M(a,b)$ from the proof of Proposition~\ref{prop:Suttles}(i), for $y=ac_1+bc_2$ (recall $c_1=s+p$ and $p\in W$ acts as $0$ on $W$). Hence $L_x|_W$ has characteristic polynomial $(\lambda-\alpha\kappa_W)^3$.

(ii) For $x=e+\nu$ we have $x^2=e+2\kappa\nu+\nu^2$, which gives $d(x)$, and $M_x=\kappa+L_\nu|_N$. Since $L_\nu^k\nu^j=\nu^{j+k}$ by the definition of principal powers, applying $L_\nu^k$ to
$d(x)=(2\kappa-1)\nu+\nu^2$ yields the last formula.
\end{proof}

\begin{proposition}\label{prop:exLyubich}
For $x$ of weight $\alpha$, write $x=\alpha c_0+\nu$, respectively $x=\alpha e+\nu$, with $\nu\in N$.
\begin{enumerate}
\item[(a)] \emph{Abraham's unital algebra.} $\chi_{L_x}(\lambda)=(\lambda-\alpha)^6$; the rank is $5$, with train polynomial $X(X-1)^4$; the algebra is power-associative, not monogenic, and generated by $c_0+c_1$ and $c_2$.
\item[(b)] \emph{Abraham's idempotent algebra.} $\chi_{L_x}(\lambda)=(\lambda-\alpha)(\lambda-\tfrac\alpha2)^5$; the rank is $4$, with train polynomial $X(X-1)(X-\tfrac12)^2$; for $x\in H$, $\langle x\rangle_{\rm alg}=\operatorname{span}\{x,\nu^2,\nu^3\}$; the algebra is not power-associative.
\item[(c)] \emph{Holgate's algebra.} $B=\operatorname{span}\{c_0+c_2,\,c_1-c_2,\,c_3,c_4,c_5\}$, and $\chi_{L_x|_B}(\lambda)=(\lambda-\alpha)(\lambda-\tfrac\alpha2)^4$. The rank is $4$. The weight-zero ideal $N_B$ is nilpotent, with $N_B^{\langle2\rangle}=\operatorname{span}\{c_3,c_4-c_5\}$, $N_B^{\langle3\rangle}=\K{}(c_4-c_5)$ and $N_B^{\langle4\rangle}=0$. The algebra $B$ is not monogenic, not power-associative and not genetic.
\item[(d)] \emph{Ouattara's algebra.} $\chi_{L_x}(\lambda)=(\lambda-\alpha)\lambda^2(\lambda-\tfrac\alpha2)^3$; the rank is $5$, with train polynomial $X^2(X-1)(X-\tfrac12)^2$; the algebra is not monogenic, not power-associative, and generated by $e+c_1$ and $c_2$.
\end{enumerate}
Together with Proposition~\ref{prop:A4} and Theorems~\ref{thm:A6} and \ref{thm:A5}, this shows that all the algebras of Table 1 are train algebras in the sense of Lyubich.
\end{proposition}
\begin{proof}
We use Proposition~\ref{prop:Suttles} and Lemma~\ref{lem:constr}: $N$ is power-associative with $\nu^4=0$ for all $\nu\in N$, $L_\nu|_N$ is nilpotent, $L_\nu^k\nu^j=\nu^{j+k}$, and $\nu=c_1+c_2$ has $\nu^2=2c_3$ and $\nu^3=2(c_4+c_5)\neq0$.

(a) Here $(\kappa_U,\kappa_W)=(1,1)$, so $\chi_{L_x}$ is given by Lemma~\ref{lem:constr}(i). For $x=c_0+\nu\in H$, Lemma~\ref{lem:constr}(ii) furnishes $d(x)=\nu+\nu^2$ and $(M_x-1)^kd(x)=\nu^{k+1}+\nu^{k+2}$. Thus $(X-1)^3\in I$, since $(M_x-1)^3d(x)=\nu^4+\nu^5=0$;
and $(X-1)^2\notin I$, since for $\nu=c_1+c_2$ one has
$(M_x-1)^2d(x)=\nu^3+\nu^4=\nu^3\ne0$.
According to Lemma~\ref{lem:rank}, the rank is $5$. The algebra $\K{}c_0+\operatorname{span}\{\nu,\nu^2,\nu^3\}$ is associative, of dimension at most~$4$, and contains
$x$. Hence $\langle x\rangle_{\rm alg}$, being a subalgebra of it, is associative of dimension at most~$4<6$. Therefore $A$ is
power-associative and not monogenic.
 Finally, $(c_0+c_1)^2=c_0+2c_1$ yields $c_1=(c_0+c_1)^2-(c_0+c_1)$, then $c_0$, and then $c_3=c_1c_2$, $c_4=c_1c_3$, $c_5=c_2c_3$.

(b) In this case $(\kappa_U,\kappa_W)=(\tfrac12,\tfrac12)$, so $\chi_{L_x}$ is given by Lemma~\ref{lem:constr}(i). For $x=c_0+\nu\in H$, Lemma~\ref{lem:constr}(ii) gives $d(x)=\nu^2$ and $(M_x-\tfrac12)^kd(x)=\nu^{k+2}$. Thus $(X-\tfrac12)^2\in I$, since
$(M_x-\tfrac12)^2d(x)=\nu^4=0$; and $X-\tfrac12\notin I$,
since for $\nu=c_1+c_2$ one has
$(M_x-\tfrac12)d(x)=\nu^3\ne0$. Hence the rank is $4$.
Moreover $x^2=x+\nu^2$, $x\nu^2=\tfrac12\nu^2+\nu^3$, $x\nu^3=\tfrac12\nu^3$, and $\nu^i\nu^j=\nu^{i+j}=0$ for $i+j\ge4$; so $\operatorname{span}\{x,\nu^2,\nu^3\}$ is the subalgebra generated by $x$. For $x=c_0+c_2+c_4$ one finds $x^2=x+2c_3$,
$x^4=x+\tfrac72c_3+4c_5$ and $(x^2)^2=x+4c_3+4c_5$, so
$(x^2)^2-x^4=\tfrac12c_3$.

The proofs of (c) and (d) are direct computations that follow the same steps, using Lemma~\ref{lem:constr}.

(c) The span $B$ is closed under multiplication: $(c_0+c_2)^2=c_0+c_2$, $(c_0+c_2)(c_1-c_2)=\tfrac12(c_1-c_2)+c_3$, $(c_1-c_2)^2=-2c_3$, and $W$ is an ideal. It contains $c_0+c_1+c_5$ and $c_0+c_2$, and is generated by them: their difference is $m=c_1-c_2+c_5$, and $m^2=-4c_3$, $(c_0+c_2)c_3=\tfrac12c_3+c_5$, $mc_3=c_4-c_5$ give successively $c_3$, $c_5$, $c_4$ and $c_1-c_2=m-c_5$. For $w=c_1-c_2$ one has $wc_3=c_4-c_5$, $wc_4=wc_5=-c_3$, and $W^2=0$, which gives the powers of $N_B$. The characteristic polynomial follows from (b), $N_B$ being invariant under $L_x$. For the rank, $B$ inherits $(X-\tfrac12)^2\in I$ from (b); the element $x=(c_0+c_2)-(c_1-c_2)=c_0-c_1+2c_2$ belongs to $B$, with $\nu=-c_1+2c_2$ and $(M_x-\tfrac12)d(x)=\nu^3=4c_4-8c_5\neq0$, so the rank is $4$. By (b), $\dim\langle x\rangle_{\rm alg}\le3$, so $B$ is not monogenic, and $c_0+c_2+c_4\in B$ shows that $B$ is not power-associative. Finally, the operator $T=L_{c_1-c_2}L_{c_0+c_2}$ satisfies
$T(c_4-c_5)=c_4-c_5$, so $T$ has the nonzero eigenvalue
$1$. Since $c_1-c_2\in N_B$, Lemma~\ref{lem:obstruction}
gives again that $B$ is not genetic, as proved in
\cite{Hol88}.

(d) Now $(\kappa_U,\kappa_W)=(0,\tfrac12)$, so $\chi_{L_x}$ is given by Lemma~\ref{lem:constr}(i). For $x=e+u+w\in H$ with $u=ac_1+bc_2\in U$ and $w\in W$, $M=M_x$ maps $N$ into $W$ and acts on $W$ as $\tfrac12\mathrm{id}+L_u|_W$. Put $\Lambda=L_u|_W$:
\[
\Lambda:\ c_3\mapsto ac_4+bc_5,\quad c_4\mapsto bc_3,\quad c_5\mapsto-ac_3,
\]
so that $\Lambda^2c_3=0$ and $\Lambda^3=0$. Since $eu=0$, $2ew=w$ and $w^2=0$,
\[
d(x)=-u+2ab\,c_3+2\Lambda w,\qquad M_xd(x)=-ab\,c_3+2ab\Lambda c_3+2\Lambda^2w.
\]

\emph{Rank.} As $M_x-\tfrac12=\Lambda$ on $W$, we get $(M_x-\tfrac12)^2M_xd(x)=\Lambda^2M_xd(x)=0$, so $X(X-\tfrac12)^2\in I$. On $N/W$, $M_x$ induces $0$ and $d(x)\equiv-u$, so $(M_x-\tfrac12)^2d(x)\equiv-\tfrac14u\not\equiv0$ when $u\neq0$. Moreover $(M_x-\tfrac12)M_xd(x)=\Lambda M_xd(x)=-ab(ac_4+bc_5)\ne0$ for $a=b=1$. These two computations show that $(X-\tfrac12)^2\notin I$ and $X(X-\tfrac12)\notin I$, that is, the quotients of $Q=X(X-\tfrac12)^2\in I$ by its irreducible factors $X$ and $X-\tfrac12$ are not in $I$; hence, by Lemma~\ref{lem:rank}(iii), the rank is $\deg Q+2=5$.

\emph{Not monogenic.} Every $x=\alpha e+u+w$ belongs to the subalgebra $\K{}e\oplus \K{}u\oplus W$, which is closed under multiplication (because $e^2=e$, $eu=0$, $eW\subseteq W$, $u^2\in\mathfrak S^2=W$, $uW\subseteq W$ and $W^2=0$) and has dimension at most $5<6$; hence $\langle x\rangle_{\rm alg}\ne A$, and the algebra is not monogenic.

\emph{Generic subalgebra of dimension $4$.} We have $\dim\langle x\rangle_{\rm alg}=4$ for generic $x$ (the dagger in Table 1). Write $d=d(x)=-u+w_1$ with $w_1=2ab\,c_3+2\Lambda w\in W$; then $u^2=2ab\,c_3$, $W^2=0$, and $Md=-ab\,c_3+\Lambda w_1$ (computed above), so that $d^2=u^2-2uw_1=2ab\,c_3-2\Lambda w_1=-2Md$. Put $Z=\operatorname{span}\{d,Md,M^2d\}$. Since $X(X-\tfrac12)^2\in I$, $M^3d=M^2d-\tfrac14Md\in Z$, so $xZ=MZ\subseteq Z$; and since $Md,M^2d\in W$, $W^2=0$ and $\Lambda=M-\tfrac12$ on $W$, we get $d\cdot Md=-\Lambda Md=-(M^2d-\tfrac12Md)$, $d\cdot M^2d=-(M^3d-\tfrac12M^2d)$, and $Md\cdot M^2d=(M^2d)^2=(Md)^2=0$; all these lie in $Z$. Hence $\K{}x\oplus Z$ is a subalgebra containing $x$, and it is generated by $x$ (it contains $x^2=x+d$ and the principal powers), so $\dim\langle x\rangle_{\rm alg}=1+\dim Z\le4$. For $w=0$ and $ab\ne0$ one finds $Md=-ab\,c_3+2ab(ac_4+bc_5)$ and $M^2d=-\tfrac12ab\,c_3$, so $d,Md,M^2d$ are linearly independent and $\dim\langle x\rangle_{\rm alg}=4$; linear independence being an open condition on $x$, this holds for generic $x$.

\emph{Two generators.} For $y=e+c_1$ one has $y^2=e$, so $e$ and $c_1$ lie in $\langle y,c_2\rangle_{\rm alg}$, and then $c_3=c_1c_2$, $c_4=c_1c_3$, $c_5=c_2c_3$.

\emph{Not power-associative.} For $x=e-c_1-c_2-c_3-c_4-c_5$, one finds $x^2=e+c_3+c_4+c_5$, $(x^2)^2=x^2$ and $x^4=e-\tfrac12c_3-c_4-c_5$. Hence $(x^2)^2-x^4=\tfrac32c_3+2c_4+2c_5\ne0$.
\end{proof}

In particular, $A_5(\varepsilon)$ and $A_6$ disprove Holgate's assertion even for train algebras in the sense of Lyubich.

\medskip
\begin{center}
\footnotesize\setlength{\tabcolsep}{3pt}
\begin{tabular}{lcccccccccc}
 & dim & rank & gen. & $\dim\langle x\rangle_{\rm alg}$ & $N$ nilp. & $N$ p.-a. & $A$ p.-a. & genetic & sp.\ train & Lyub.\\ \hline
Abraham, unital & 6 & 5 & 2 & 4 & no & yes & yes & no & no & yes\\
Abraham, idempotent & 6 & 4 & 3\,$^\ddagger$ & 3 & no & yes & no & no & no & yes\\
Ouattara & 6 & 5 & 2 & 4\,$^\dagger$ & no & yes & no & no & no & yes\\
Holgate's $B$ & 5 & 4 & 2 & 3 & yes & yes & no & no & no & yes\\
$A_6$ & 6 & 7 & 1 & 6 & no & yes & no & no & no & yes\\
$A_5(\varepsilon)$, $\varepsilon\in \K{}$ & 5 & 6 & 1 & 5 & yes & yes & no & no & no & yes\\
$A_4(\mu)$ & 4 & 5 & 1 & 4 & yes & yes & no & yes & no & yes
\end{tabular}
\end{center}

\bigskip

\begingroup
\footnotesize
\noindent
\textbf{Table 1.} Comparison of the seven examples.
Here gen.\ denotes the least number of generators,
$\dim\langle x\rangle_{\rm alg}$ the dimension of
the subalgebra generated by a generic $x\in H$,
nilp.\ stands for nilpotent, p.-a.\ for
power-associative, sp.\ train for special train,
and Lyub.\ for train algebra in the sense of Lyubich.
The entries follow from Propositions~\ref{prop:A4},
\ref{prop:Suttles}, \ref{prop:exLyubich}
and Theorems~\ref{thm:A6}, \ref{thm:A5}. The data for Holgate's $B$ are from \cite{Hol88}.
The entries marked $\dagger$ and $\ddagger$ refer to Proposition~\ref{prop:exLyubich}(d)
and \cite[\S4, p.~318]{Hol84}, respectively.
For the monogenic examples, the generic dimension equals $\dim A$, since the set of generators in $\Ho$ is a nonempty Zariski-open
subset of $\Ho$.
\par
\endgroup

\begin{remark}[discussion]\label{rem:discussion}
(a) \emph{Location of the obstructions.} In all seven examples the weight-zero ideal is power-associative, while the whole algebra is power-associative only for Abraham's unital example: the failure of power-associativity lies in the action of the weight-one element on $N$, not in the structure of $N$ itself. The same holds for the failure of geneticity in the two non-genetic examples with nilpotent weight-zero ideal, Holgate's algebra $B$ and $A_5(\varepsilon)$: the obstructions $L_{c_1-c_2}L_{c_0+c_2}$ and $L_nL_e$ involve a factor of weight one. For Abraham's algebras, Ouattara's algebra and $A_6$, by contrast, the non-nilpotent weight-zero ideal already forbids geneticity, since a canonical basis forces $N$ to act nilpotently along its flag. To summarize, all the algebras of Table 1 are train algebras in the sense of Lyubich. All of them are non-genetic except $A_4(\mu)$, which is genetic but not special train.

(b) \emph{The power-associative case.} Ouattara \cite[Th.~4.1 and Rem.~4.2]{OuaJ91} proved that a principal train algebra which is power-associative and of dimension at most $5$ is a genetic algebra, and that this fails in dimension $6$, by an example of Abraham. Theorem~A does not assume power-associativity, but is limited to dimension at most $4$. In dimension $5$, the assumption of power-associativity cannot be dropped: the algebras $A_5(\varepsilon)$ are not genetic and not power-associative. Abraham's unital algebra is power-associative and not genetic, with dimension $6$ and rank $5$; it is not monogenic.

(c) \emph{Small rank.} Holgate's assertion does hold in small rank. For rank $2$ (Etherington, see \cite{Abr76}) and rank $3$ (Abraham \cite[Th.~2]{Abr76} in characteristic zero, and \cite[Th.~3.32]{WB80} in characteristic different from $2$), every principal train algebra is special train, hence genetic; see also \cite{Cos90}. For rank $4$, L\'opez-S\'anchez and Rodr\'iguez Santa Mar\'ia \cite[Th.~2]{LSRS96} proved, over an infinite field of characteristic different from $2$ and $3$, that for every $x$ with $\omega(x)\ne0$ the subalgebra generated by $x$ is special train, hence genetic. So, over an infinite field of characteristic different from $2$ and $3$, the monogenic counterexamples to Holgate's assertion must have rank at least $5$; the smallest rank known to us is $6$, attained by the algebras $A_5(\varepsilon)$. The algebra $A_6$ has rank $7$. We do not know whether there is a monogenic principal train algebra of rank $5$ which is not genetic; see Question~\ref{q:rank5} below. Note that $A_4(\mu)$, $A_5(\varepsilon)$ and $A_6$ all have rank $\dim A+1$, the largest value allowed by \cite[Prop.~3.5.12]{Lyu92}. By Lyubich's characterization of the rank (footnote in \S1.2), each of them is spanned by the principal powers $x,x^2,\dots,x^{\dim A}$ of a suitable element $x$ of weight one. For $A_5(\varepsilon)$ one can choose $x=e$, since $e,e^2,\dots,e^5$ span $A_5(\varepsilon)$. For $A_4(\mu)$ and $A_6$ the choice $x=e$ does not work, since $e^3\in\operatorname{span}\{e,e^2\}$, respectively $e^4=e^3$, and another element of weight one must be chosen.
\end{remark}

\begin{question}\label{q:rank5}
Let $\K{}$ be an infinite field of characteristic different from $2$ and $3$. Is every finite-dimensional commutative principal train algebra of rank $5$ over $\K{}$ which is generated by a single element genetic?
\end{question}

In view of Theorem~A, a counterexample of rank $5$ must have dimension at least $5$. The known counterexamples $A_5(\varepsilon)$ and $A_6$ have dimensions $5$ and $6$, but ranks $6$ and $7$, not $5$.

\begin{remark}
Rank $5$ imposes a strong constraint on the generator. By Lemma~\ref{lem:rank}, if $Q_0$ is the monic generator of $I$, then $\deg Q_0=3$ and $Q_0(E)\,d(e)=0$, where $d(e)=e^2-e$. Hence $\K{}[E]\,d(e)$ has dimension at most $3$. In particular, if $\dim N\ge4$, the vector $d(e)$ cannot be
cyclic for $E$. In $A_5(\varepsilon)$, by contrast, $n$ is
cyclic: $E$ acts by $n\mapsto \varepsilon n+p$, $p\mapsto q$, $q\mapsto r$. Hence $E^2n=\varepsilon^2n+\varepsilon p+q$ and $E^3n=\varepsilon^3n+\varepsilon^2p+\varepsilon q+r$. These four vectors $n,En,E^2n,E^3n$ are linearly independent, since each of the last three involves a new basis vector, namely $p$, $q$, $r$ respectively. So $\deg Q_0=4$, which is why the rank is $6$ and not $5$. Thus, in a monogenic algebra of rank $5$ with $\dim N\ge4$, the $E$-orbit of $d(e)$ spans at most a $3$-dimensional subspace of $N$. The other directions of $N$ must therefore be produced by products of elements of $N$, and not only by the action of $E$.
\end{remark}

We have been unable to settle Question~\ref{q:rank5}. Over an algebraically closed field of characteristic different from $2$ and $3$, it is equivalent to the following extension of the key Lemma~\ref{lem:key}, without the restriction $\dim N\le3$: \emph{every monogenic principal train algebra $A\ne\K e$ of rank at most $5$ has a generator $e$ of weight one and a nonzero $z\in N$ with $Nz=0$ and $ez\in\K z$.} Indeed, such a $z$ spans an ideal of $A$. The quotient $A/\K z$ is again monogenic and satisfies the same identity (T). A canonical basis of $A$ is then obtained by induction on $\dim A$, as in the proof of Theorem~A. Recall that, by the remark following \eqref{eq:flag}, the first vector $c_0$ of a canonical basis may be replaced by any element of weight one; this is why it suffices that the statement holds for some generator of the quotient. Conversely, the last vector of a canonical basis is such a $z$. 

Every principal train algebra of rank at most $3$
is genetic by \cite{Eth40}, \cite[Th.~2]{Abr76}
and \cite[Th.~3.32]{WB80}, and every monogenic
principal train algebra of rank $4$ is genetic
by \cite[Th.~2]{LSRS96}. Thus only rank $5$ remains, and a positive answer over $\Kb$ gives one over $\K$ (Remark~\ref{rem:reduction}(b)). 

Monogenicity is essential here: Abraham's unital algebra has rank $5$ and is not monogenic (Proposition~\ref{prop:exLyubich}(a)). Its weight-zero ideal is Suttles's algebra, and by (3) a vector $z=\alpha s+\beta t+\gamma p+\delta q+\zeta r$ satisfies $Nz=0$ only if all its coordinates vanish, so no nonzero $z$ with $Nz=0$ exists.

\section{The quotient argument in Holgate's paper}\label{sec:quotient}

In this section, we allow algebras to be infinite-dimensional. We identify  the step of Holgate's argument responsible for the gap mentioned in the Introduction. The corollary in \cite{Hol84} is derived from a lemma asserting that a certain strong triangularity property passes to homomorphic images of baric algebras. In its proof, a descending sequence of ideals $I_j$ of an algebra $V$, with $\bigcap_jI_j=0$, is replaced by its image sequence $\pi(I_j)$ in a quotient $\pi\colon V\to V/R$, and the image sequence is asserted to again have zero intersection. The idea is elementary. The image of an intersection is contained in the intersection of the images, but the inclusion can be strict, and strict in the way that matters for Holgate's lemma. In $\K[T]\to\K[T]/(T^2-T)$, for instance, all the ideals $T^j\K[T]$ have the same image (see Example~\ref{ex:KT}). By contrast, what holds in general is the following linear-algebra identity.

\subsection{The linear-algebra identity}

\begin{lemma}\label{lem:quotient}
Let $V$ be a vector space, $R\subseteq V$ a subspace, and $\pi\colon V\to V/R$ the quotient map. For any family of subspaces $I_j\subseteq V$,
\[
\bigcap_j\pi(I_j)=\Bigl(\bigcap_j(I_j+R)\Bigr)\Big/R.
\]
Moreover, $\bigcap_jI_j=0$ alone does not imply $\bigcap_j\pi(I_j)=0$ (see Example~\ref{ex:KT}).
\end{lemma}

\begin{proof}
A coset $v+R$ belongs to $\pi(I_j)$ if and only if some element of $I_j$ differs from $v$ by an element of $R$, that is, $v\in I_j+R$. Requiring this for every $j$, we get: $v+R\in\bigcap_j\pi(I_j)$ if and only if $v\in\bigcap_j (I_j+R)$. Since $R\subseteq\bigcap_j (I_j+R)$, this gives the displayed identity. The final assertion is proved by Example~\ref{ex:KT}.
\end{proof}

\begin{example}\label{ex:KT}{\rm
Take $V=\K[T]$, viewed as an algebra, and
\[
I_j=T^j\K[T]\;\; (j\ge1),\qquad R=(T^2-T)\K[T].
\]
Each $I_j$ is an ideal, $I_{j+1}\subsetneq I_j$, and $\bigcap_{j\ge1}I_j=0$, since a nonzero polynomial cannot be divisible by arbitrarily high powers of $T$. The quotient $\K[T]/R$ has basis $1,\bar T$, where $\bar T=\pi(T)$, and satisfies $\bar T^2=\bar T$. For every $j\ge1$, $$\pi(I_j)=\K\bar T.$$
Indeed, $\bar T^{\,k}=\bar T$ for every $k\ge 1$, so that $\bar T^{\,j}f(\bar T)=f(1)\bar T$ for any polynomial $f$. As $f(1)$ takes every value in $\mathbb{K}$, $\pi(I_j)=\mathbb{K}\bar T$. Thus $\bigcap_j\pi(I_j)=\mathbb{K}\bar T\neq 0$, although $\bigcap_j I_j=0$.}
\end{example}

This example is compatible with a baric structure: evaluation at $T=0$ is a weight on $\K[T]$, with kernel $I_1$, which contains $R$, so $\K[T]/R$ inherits an induced weight. Moreover, $I_1I_j=I_{j+1}$, and each ideal in the chain has codimension one in its predecessor, exactly the pattern of the flag of a canonical basis, see~\eqref{eq:flag}.

If $V/R$ is finite-dimensional, the descending sequence $\pi(I_j)$ stabilizes, since $\dim(V/R)$ bounds the length of a strictly descending chain of subspaces. But stabilization does not imply that the stable value is zero: Lemma~\ref{lem:quotient} shows that one needs the additional condition $\bigcap_j(I_j+R)=R$, which is not implied by $\bigcap_jI_j=0$. On the other hand, if $I_j=0$ for some $j$ (for instance when $V$ is finite-dimensional and $\bigcap_j I_j=0$), the images vanish too. The difficulty therefore arises only for infinite-dimensional $V$.

Example~\ref{ex:KT} is not a principal train algebra, since $T$ has weight zero without being nilpotent. The same holds for the quotient $\K[T]/R\cong\K\times\K$, where $\bar T$ is a nonzero idempotent of weight zero. It only illustrates the linear-algebra phenomenon. The next example shows that the phenomenon occurs in Holgate's own setting, with the algebra $A_5(\varepsilon)$ of Theorem~\ref{thm:A5}.

\subsection{A second example, in Holgate's setting}

Let $(\mathfrak A,\omega)$ be a baric algebra with weight-zero ideal $\mathfrak N$. Holgate \cite[pp.~313--314]{Hol84} considers strictly decreasing sequences of ideals $\mathfrak A=\mathfrak B_0\supset\mathfrak B_1=\mathfrak N\supset\mathfrak B_2\supset\cdots$ subject to a condition~(2) of \cite{Hol84}, which states that $\mathfrak N\,\mathfrak B_j\subseteq\mathfrak B_{j+1}$ for all $j\ge1$. In other words, such a sequence satisfies
\begin{itemize}
\item[(H1)] $\mathfrak B_0=\mathfrak A$ and $\mathfrak B_1=\mathfrak N$;
\item[(H2)] each $\mathfrak B_j$ is an ideal of $\mathfrak A$, and $\mathfrak B_{j+1}\subseteq\mathfrak B_j$ (strictly in \cite{Hol84}; we shall only use $\subseteq$);
\item[(H3)] $\mathfrak N\,\mathfrak B_j\subseteq\mathfrak B_{j+1}$ for all $j\ge1$.
\end{itemize}

Holgate calls an algebra \emph{strongly special triangular} if every such strictly decreasing sequence of ideals has zero intersection. He proves that the free commutative non-associative algebra $\mathfrak A_1$ without identity on one generator $g$, with weight $\omega(g)=1$, is strongly special triangular \cite[Theorem~1]{Hol84}. He then states the following lemma \cite[p.~316]{Hol84}: \emph{the property of being strongly special triangular is preserved under homomorphism.} The corollary on p.~317 applies it to the quotients $\mathfrak A_1/\mathfrak R$ and concludes that any algebra with a single generator is special triangular. The case of interest is that of finite-dimensional principal train algebras with a single generator, which is the Assertion stated in the Introduction. The proof of the lemma pushes a sequence $(\mathfrak B_j)$ satisfying~(H1)--(H3), with $\bigcap_j\mathfrak B_j=0$, forward along the quotient map and asserts that the images have zero intersection; by Lemma~\ref{lem:quotient}, this is equivalent to $\bigcap_j(\mathfrak B_j+\mathfrak R)=\mathfrak R$. The next proposition shows that this fails for the projection onto $A_5(\varepsilon)$, which is a principal train algebra.

\begin{proposition}\label{prop:holgatefails}
Let $(B,\omega_B)$ be a baric algebra, and let $\pi\colon B\to A_5(\varepsilon)$ be a surjective homomorphism with $\omega\circ\pi=\omega_B$. Let $(\mathfrak B_j)_{j\ge0}$ be a sequence of ideals of $B$ satisfying {\rm(H1)--(H3)}, where $N_B=\ker\omega_B$ and (H1)--(H3) are read with $(B,N_B)$ in place of $(\mathfrak A,\mathfrak N)$. Then
\[
\bigcap_j\pi(\mathfrak B_j)\ \supseteq\ W=\spn\{p,q,r\}\neq0 .
\]
In particular, $\bigcap_j(\mathfrak B_j+\ker\pi)\neq\ker\pi$, even when $\bigcap_j\mathfrak B_j=0$.
\end{proposition}

\begin{proof}
Put $J_j=\pi(\mathfrak B_j)$. Since $\pi$ is surjective, each $J_j$ is an ideal of $A_5(\varepsilon)$, and $J_{j+1}\subseteq J_j$. Moreover $J_0=A_5(\varepsilon)$ and $J_1=\pi(N_B)=N$: the inclusion $\subseteq$ holds because $\omega\circ\pi=\omega_B$; conversely, if $a=\pi(b)\in N$, then $\omega_B(b)=\omega(a)=0$. Hence $NJ_j=\pi(N_B\mathfrak B_j)\subseteq J_{j+1}$ for $j\ge1$.

Let $T=L_nL_e$. Since $J_j$ is an ideal, $L_eJ_j\subseteq J_j$, and $L_nJ_j\subseteq NJ_j\subseteq J_{j+1}$; hence $TJ_j\subseteq J_{j+1}$ for $j\ge1$. By Theorem~\ref{thm:A5}, $Tp=p$ and $Tq=-q$, for every $\varepsilon$. As $p,q\in N=J_1$, an induction on $j\ge1$ gives $p,q\in J_j$ for all $j$: if $p\in J_j$, then $p=Tp\in TJ_j\subseteq J_{j+1}$, and likewise $q=-Tq\in J_{j+1}$. Since each $J_j$ is an ideal, it also contains $r=eq$. Thus $W\subseteq J_j$ for every $j$. The last assertion follows from Lemma~\ref{lem:quotient}.
\end{proof}

\subsection{Consequences}
Since $A_5(\varepsilon)$ is generated by $e$ (Theorem~\ref{thm:A5}), the universal property of the free commutative non-associative algebra $\mathfrak A_1$ gives a homomorphism $\pi\colon\mathfrak A_1\to A_5(\varepsilon)$ with $g\mapsto e$. It is surjective because $e$ generates, and it is a homomorphism of baric algebras since $\omega(g)=\omega(e)=1$. 
By Proposition~\ref{prop:holgatefails}, every sequence of $\mathfrak A_1$ satisfying (H1)--(H3) has images whose intersection contains $W$: the passage to the quotient fails for $\mathfrak R=\ker\pi$. Such sequences with zero intersection exist, independently of \cite{Hol84}. Let $D_j\subseteq\mathfrak A_1$ be the span of the monomials of degree at least $j$ in $g$ (monomials in the free commutative non-associative algebra, with the principal powers $g^j=g^{j-1}g$ among them), and $\mathfrak B_j=\mathfrak N\cap D_j$ for $j\ge1$ (with $\mathfrak B_0=\mathfrak A_1$). These are ideals (the degree is additive under products, so each $D_j$ is an ideal, and $\mathfrak N\subseteq\mathfrak A_1=D_1$ gives $\mathfrak N D_j\subseteq D_1D_j\subseteq D_{j+1}$), $\mathfrak B_1=\mathfrak N$, $\mathfrak N\mathfrak B_j\subseteq D_{j+1}\cap\mathfrak N=\mathfrak B_{j+1}$, and $\bigcap_j\mathfrak B_j=0$, so (H1)--(H3) hold. The inclusions are strict: $g^j-g^{j+1}\in\mathfrak B_j\setminus\mathfrak B_{j+1}$. 

Since $\bigcap_j\pi(\mathfrak B_j)\supseteq W\ne0$, the step ``zero intersection passes to the image'' fails for this sequence and for $\pi\colon\mathfrak A_1\to A_5(\varepsilon)$. Moreover, (H1)--(H3) are exactly condition~(2) of \cite{Hol84} (with $\subseteq$ in place of $\subset$ in (H2)). Hence, the equality used in Holgate's proof of the lemma (the vanishing of the intersection of the images of his ideals in the quotient) is false for $\pi\colon\mathfrak A_1\to A_5(\varepsilon)$.

We do not claim more: whether $A_5(\varepsilon)$ itself fails to be ``strongly special triangular'' depends on how the definition is read in finite dimension, where an infinite strictly decreasing sequence of subspaces does not exist. (Holgate's proof also deletes repetitions among the images \cite[p.~317]{Hol84}; here the images $J_j$ stabilize at a subspace containing $W\ne0$, so this step does not restore the vanishing of the intersection.) 

The same argument applies to $A_6$ with $T=L_sL_t$: both $s$ and $t$ lie in $N$, so $TJ_j\subseteq J_{j+2}\subseteq J_{j+1}$ for $j\ge1$, and $Tp=p$, $Tq=-q$ by Theorem~\ref{thm:A6}. As above, induction gives $p,q\in J_j$ for all $j$; then $r=tq\in J_j$ as well, so $W\subseteq J_j$ for every $j$.

Whatever the status of the lemma, the corollary of \cite{Hol84}, read as the Assertion, is false by Theorems~\ref{thm:A6} and~\ref{thm:A5}. Hence, neither a repair of the lemma nor any other argument can establish it.

\medskip\bigskip\noindent\emph{Use of AI tools.} Parts of this work were developed with the assistance of AI systems, both for exploring candidate constructions and for computational verification. All statements and proofs have been checked by the authors, who carry full responsibility for this text.


\end{document}